\documentclass[12pt,a4paper]{article}
\usepackage[T1]{fontenc}
\usepackage[utf8]{inputenc}
\usepackage{lmodern,amsmath,amssymb,amsthm,bm}
\usepackage{array,booktabs,longtable,multirow,enumitem,setspace,authblk,graphicx}
\usepackage{xcolor}
\usepackage[title,titletoc]{appendix}
\usepackage{multicol}
\usepackage{microtype,needspace}
\usepackage[margin=2cm]{geometry}
\usepackage[hidelinks,hyperfootnotes=false]{hyperref}
\hypersetup{pdftitle={Three-row perfect difference matrices: existence and applications},pdfauthor={Menglong Zhang, Gennian Ge and Hengjia Wei}}
\numberwithin{equation}{section}
\numberwithin{table}{section}
\newtheorem{Theorem}{Theorem}[section]

\newtheorem{Corollary}{Corollary}[section]
\newtheorem{Conjecture}{Conjecture}[section]
\newtheorem{Lemma}{Lemma}[section]
\theoremstyle{definition}
\newtheorem{Construction}{Construction}[section]
\newtheorem{Example}{Example}[section]
\newtheorem{Definition}{Definition}[section]
\theoremstyle{remark}
\newtheorem{Remark}{Remark}[section]

\allowdisplaybreaks[2]
\begin{document}
\title{Constructions of perfect difference matrices and their
applications}
\author[a]{Menglong Zhang}
\affil[a]{Institute of Mathematics and Interdisciplinary Sciences, Xidian University, Xi'an, 710126, P.R. China}
\author[b]{Gennian Ge}
\affil[b]{School of Mathematical Sciences, Capital Normal University, Beijing 100048, P.R. China}
\author[c]{Hengjia Wei}
\affil[c]{School of Mathematics and Statistics, Xi'an Jiaotong University, Xi'an 710049, P.R. China}
\renewcommand*{\Affilfont}{\small\it}

\renewcommand\Authands{ and }

\affil[ ]{mlzhang@bjtu.edu.cn; gnge@zju.edu.cn; hjwei05@gmail.com}
\date{}

\maketitle

\footnotetext{Menglong Zhang is supported by the National Natural Science Foundation of China under Grant 12601639. Gennian Ge is supported by the National Key Research and Development Program of China under Grant 2025YFC3409900, the National Natural Science Foundation of China under Grant 12231014, and Beijing Scholars Program. Hengjia Wei is supported by the National Natural Science Foundation of China under Grant 12371523.}

\begin{abstract}
We study the existence spectrum of perfect difference matrices and show that
for every odd integer $v\geq 3$, a three-row perfect difference matrix of
order $v$ exists if and only if $v\notin\{3,9,11\}$. To prove the existence result,
we introduce a new class of combinatorial configurations called difference interval families and develop a new construction of perfect difference packings that combines these families with auxiliary vectors.
Using this construction, we also obtain, for every
$v\equiv 9\pmod{12}$ with $v\geq 45$, a perfect difference family with one
block of size $5$ and $(v-21)/12$ blocks of size $4$. Combining the matrix
existence result with explicit constructions for small thresholds, we prove
Laufer's conjecture that a $(2c-1,4,c)$-perfect system of difference sets
exists for every positive integer $c\ne 2$.
We also determine the minimum scopes for a class of difference triangle sets and the minimum lengths for the corresponding nonconstant-weight strict optical orthogonal codes, and construct perfect geometric orthogonal codes.
\end{abstract}
\noindent\textbf{Keywords:} Perfect difference matrix; difference interval family; perfect difference packing; perfect system of difference sets; difference triangle set; orthogonal code.
\section{Introduction}\label{sec:intro}
For an odd positive integer $v$, write $I_v=\{-(v-1)/2,\ldots,-1,0,1,\ldots,(v-1)/2\}.$
A \emph{perfect difference matrix}, denoted by PDM$(k,v)$, is a $k\times v$ integer matrix $D=(d_{ij})$ in which every row is a permutation of $I_v$ and, for every pair of distinct rows $r,s$, the multiset
\[
 \{d_{rj}-d_{sj}:1\leq j\leq v\}
\]
is also $I_v$. Differences are taken in the integers. Thus the requirement includes both distinctness and the absence of differences outside the centered interval.

\begin{Example}[{\cite[Table VI]{zt}}]\label{eg:PDM(3,5/7)}
The matrices
\[
\begin{pmatrix}
-2&-1&0&1&2\\
-2&0&2&-1&1\\
-1&-2&2&1&0
\end{pmatrix}
\quad\text{and}\quad
\begin{pmatrix}
-3&-2&-1&0&1&2&3\\
-3&-1&1&3&-2&0&2\\
-1&-3&2&0&-2&3&1
\end{pmatrix}
\]
are a PDM$(3,5)$ and a PDM$(3,7)$, respectively.
\end{Example}

Let $N(v)$ be the largest $k$ for which a PDM$(k,v)$ exists. For a PDM$(k,v)$, reducing the entries modulo $v$ and adjoining a zero row produces a $(v,k+1,1)$-cyclic difference matrix: the difference of any two rows contains every element of $\mathbb Z_v$ once. The standard bound on the number of rows of a cyclic difference matrix gives $N(v)\leq v-1$ \cite[Corollary 8.15]{Evans18}. Cyclic difference matrices have attracted considerable attention (see \cite{ag05,Evans02,Evans07,Ge,zfw}). Here the additional restriction on integer differences is essential.

Kotzig and Laufer \cite{kl78} proved $N(v)\geq2$ for every odd $v\geq3$, so $N(3)=2$. Previous constructions settle the odd orders $5\leq v\leq201$, apart from $9$ and $11$, for which $N(9)=N(11)=2$ \cite{gms,wc2010}. Sun, Yu, and Wu \cite[Theorem 2.16]{syw} extended the range of known constructions, with possible exceptions remaining in their stated range. More recently, Liu, Feng, Wang, and Zhang established the following infinite class.
\begin{Theorem}[{\cite[Theorem 6.3]{LFWZ}}]\label{thm:PDM(3,12t+1)}
A PDM$(3,v)$ exists for every $v\equiv1\pmod{12}$ with $v\geq13$.
\end{Theorem}
Our main result completes the existence spectrum.
\begin{Theorem}\label{thm:main_PDM(3,v)}
For every odd integer $v\geq3$, a PDM$(3,v)$ exists if and only if
\[
 v\notin\{3,9,11\}.
\]
\end{Theorem}

The existence problem for perfect difference matrices has two equivalent formulations: one in terms of additive sequences of permutations and the other in terms of properly centered permutation matrices. Let $X$ be a set of $v$ distinct integers. An \emph{additive sequence of permutations} with basis $X$, denoted by ASP$(k,v)$, is a sequence $(\boldsymbol{x}^{(1)},\ldots,\boldsymbol{x}^{(k)})$ of permutations of $X$ such that the coordinatewise sum of every consecutive subsequence is again a permutation of $X$.
The additive sequences of permutations were used to construct large perfect systems of difference sets from smaller ones in \cite{mathon}.

For odd $v$, represent a $v\times v$ permutation matrix by the vector $\boldsymbol{p}=(p_1,\ldots,p_v)^{\mathsf T}$, where $p_i$ is the column containing the unique $1$ in row $i$. Two such matrices, represented by $\boldsymbol{p}$ and $\boldsymbol{q}$, form a \emph{properly centered pair} if the multiset of differences $\{p_i-q_i:1\leq i\leq v\}$ is exactly $I_v$. Properly centered permutation matrices arise in the study of radar arrays \cite{zt}.

The following lemma states the equivalence of the three formulations.

\begin{Lemma}[{\cite{cwf,gms}}]\label{lem:equ_PDM_ASP}
A PDM$(k,v)$, an ASP$(k,v)$ with basis $I_v$, and a set of $k$ pairwise properly centered $v\times v$ permutation matrices are equivalent.
\end{Lemma}
\begin{Corollary}\label{cor:ASP}
For odd $v\geq3$, an ASP$(3,v)$ with basis $I_v$, and a set of three pairwise properly centered $v\times v$ permutation matrices, exist precisely when $v\notin\{3,9,11\}$.
\end{Corollary}

The rest of this paper is organized as follows. Section~\ref{sec:preliminaries} introduces the basic concepts and reviews known constructions of perfect difference matrices. Section~\ref{sec:PDF} introduces difference interval families and develops a new construction of perfect difference packings, which we use to obtain perfect difference families with prescribed block sizes. Section~\ref{sec:PDM} proves Theorem~\ref{thm:main_PDM(3,v)}. Section~\ref{sec:application} proves Laufer's conjecture and presents applications to difference triangle sets, nonconstant-weight strict optical orthogonal codes, and perfect geometric orthogonal codes. Section~\ref{sec:conluding} discusses open problems. The appendices provide the construction data.

\section{Preliminaries}\label{sec:preliminaries}
For integers $a$ and $b$, define
\[
[a,b]:=
\begin{cases}
\{a,a+1,\ldots,b\}, & a\le b,\\
\emptyset, & a>b,
\end{cases}
\]
and $[a,b):=[a,b]\setminus\{b\}$.
Difference collections and their unions are always interpreted as multisets; ordinary sets are used for blocks, intervals, and leaves.

Let $v$ be odd and positive, let $K$ be a set of integers at least $2$, and let $L\subseteq[1,(v-1)/2]$. A \emph{$(v,K,1)$-perfect difference packing} (PDP) with \emph{leave} $L$ is a family $\mathcal F$ of finite sets of nonnegative integers, called \emph{base blocks}, with $|F|\in K$ and the multiset equality
\begin{equation}\label{eq:PDP}
 \Delta^+\mathcal F
 :=\biguplus_{F\in\mathcal F}\{x-y:x,y\in F,\ x>y\}
 =[1,(v-1)/2]\setminus L.
\end{equation}
Here $\biguplus$ denotes multiset union, so each occurrence of a positive difference is counted separately. Thus \eqref{eq:PDP} requires each integer in $[1,(v-1)/2]\setminus L$ to occur exactly once as a positive difference and no other positive differences to occur.

For any base block $F\in\mathcal F$, we call $x-y$ a {\em positive difference} from $F$ if $x,y\in F$ and $x>y$.
\eqref{eq:PDP} means that no positive difference is repeated or lies outside the stated interval. Blocks may be translated independently, so we normalize them to contain $0$ as their least element. A perfect difference packing with $L=\emptyset$ is a \emph{perfect difference family} (PDF). A $(v,K,1)$-PDP with leave $L$ is called \emph{$(h,r)$-regular}, if $L=\{r,2r,\ldots,hr\}$ for integers $h\geq0$ and $r\geq1$. When $K=\{k\}$, we write $k$ in place of $K$.

A \emph{transversal design} TD$(n,k)$ consists of $nk$ points partitioned into $n$ groups of size $k$, together with blocks of size $n$, such that every pair from distinct groups lies in exactly one block and no block contains two points from one group. A \emph{parallel class} is a collection of blocks partitioning the points.
A \emph{modified group divisible design}, or $K$-MGDD of type $m^n$, has $n$ groups of size $m$ and $m$ holes of size $n$, with every group meeting every hole once. Its blocks have sizes in $K$, contain no pair from a common group or hole, and cover every other pair once. Interchanging groups and holes interchanges $m$ and $n$. In particular, adjoining the holes to a $4$-MGDD of type $m^4$ gives a TD$(4,m)$ with a parallel class.
\begin{Lemma}[{\cite[Theorem 1.4]{GWW}}]\label{lem:4-MGDD}
A $4$-MGDD of type $m^n$ exists if and only if $m,n\geq4$ and
$(m-1)(n-1)\equiv0\pmod3$, except when $\{m,n\}=\{4,6\}$.
\end{Lemma}

Let $v,h$ be positive odd integers with $h\leq v$, and let $r\geq1$. An \emph{incomplete perfect difference matrix with a regular hole}, denoted by IPDM$(k,v;h,r)$, is a $k\times(v-h)$ matrix whose rows are permutations of
$I_v\setminus(rI_h+r')$ for some common integer $r'$ with $rI_h+r'\subseteq I_v$, and whose pairwise row-difference multisets are $I_v\setminus rI_h$. Here $rI_h\subseteq I_v$ is also required.
The following construction explains why regular leaves are useful: the uncovered differences are exactly those that can be supplied by a smaller perfect difference matrix.
\begin{Lemma}[{\cite[Theorem 3.13]{gms}}]\label{lem:PDP->PDM}
Let $v,h$ be positive odd integers with $h\leq v$, and let $r\geq1$. If an $((h-1)/2,r)$-regular $(v,K,1)$-PDP exists and there is a TD$(n,k)$ with a parallel class for each $k\in K$, then an IPDM$(n-1,v;h,r)$ exists. If a PDM$(n-1,h)$ also exists, then a PDM$(n-1,v)$ exists.
\end{Lemma}
Indeed, the last assertion fills the missing columns with $rD_h+r'$, where $D_h$ is the smaller PDM; the common translation preserves row differences.
A perfect difference family is the case $h=1$, for which the required smaller matrix is a single zero column.
\begin{Lemma}[{\cite[Theorem 4.2]{glm}}]\label{lem:PDF->PDM}
If a $(v,K,1)$-PDF exists and there is a TD$(n,k)$ with a parallel class for each $k\in K$, then a PDM$(n-1,v)$ exists.
\end{Lemma}

Lemma~\ref{lem:4-MGDD} gives a TD$(4,4)$ and a TD$(4,5)$, each with a parallel class. In the proof of Theorem~\ref{thm:main_PDM(3,v)}, we use these designs together with Lemma~\ref{lem:PDP->PDM} to construct three-row perfect difference matrices from perfect difference packings with block sizes $4$ and $5$. These packings have leaves $\emptyset$, $\{1,2\}$, and $\{r,2r,3r\}$; the resulting IPDMs have holes of orders $1$, $5$, and $7$, respectively.

\section{Constructing perfect difference packings and families}\label{sec:PDF}

We now turn to the construction of the perfect difference packings needed for Lemma~\ref{lem:PDP->PDM}. We first introduce difference interval families to organize the positive differences into groups of arithmetic progressions. We then use auxiliary vectors to assign distinct residue classes to the progressions within each group and to separate adjacent groups. This gives a packing with a leave of bounded size. To obtain a perfect difference family, we add base blocks whose positive differences cover the leave exactly once.

\subsection{Difference interval families and a new construction of PDPs}\label{subsec:dif-packing}
Let $u$ be a positive even integer and let $k\geq2$. We represent the coordinates of a vector $\boldsymbol b=(b_0,\ldots,b_{k-1})$ over $\mathbb Z_u$ by integers in $\{0,\ldots,u-1\}$; all subtractions and interval endpoints below are taken in $\mathbb Z$. 

For coordinate positions $0\leq r<s\leq k-1$, put $\delta=b_s-b_r$ and $d=s-r$. Define the \emph{difference interval}
\begin{equation}\label{eq:difference-interval}
 I_{r,s}(\boldsymbol b)=
 \begin{cases}
 [\delta,\delta+d),&\delta\geq0,\\
 [-\delta-d,-\delta),&\delta<0.
 \end{cases}
\end{equation}
Its length is $d$, the distance between the two coordinate positions. The order of coordinates matters, and repeated coordinates are allowed. Let
\[
 \mathcal I(\boldsymbol b)
 =\mathop{\biguplus}_{0\leq r<s<k}\{I_{r,s}(\boldsymbol b)\}
 \ \text{ and }\
 \mathcal I(\mathcal B)=\mathop{\biguplus}_{\boldsymbol b\in\mathcal B}\mathcal I(\boldsymbol b).
\]
These are multisets \emph{of intervals}: each coordinate pair contributes one occurrence of its interval, even when another pair produces the same interval.

\begin{Definition}\label{def:DIF}
A family $\mathcal B$ of ordered $k$-vectors over $\mathbb Z_u$ is a \emph{$(u,k)$-difference interval family}, abbreviated \emph{$(u,k)$-DIF}, if the distinct intervals $J_1,\ldots,J_m$ in $\mathcal I(\mathcal B)$ satisfy:
\begin{enumerate}[label=\textup{(\roman*)},leftmargin=2.6em]
\item they form a partition of $[0,u/2)$;
\item each $J_h$ occurs exactly $|J_h|$ times in $\mathcal I(\mathcal B)$.
\end{enumerate}
\end{Definition}
\noindent
Note that in part~\textup{(i)}, each distinct interval is used only once in the partition, and its elements are treated as integers rather than reduced modulo $u$.

\begin{Remark}[Relation to perfect layered difference families]\label{rem:DIF-PLDF}
A DIF is a perfect layered difference family (PLDF). To see the relationship, give every integer in $I_{r,s}(\boldsymbol b)$ weight $1/(s-r)$. An interval $J_h$ of length $d_h$ occurs $d_h$ times, so each of its integers receives total weight $d_h/d_h=1$. In group-ring notation, this gives
\begin{equation}\label{eq:pldf-group-ring}
 \Delta^{*+}\mathcal B
 :=\sum_{\boldsymbol b\in\mathcal B}\sum_{0\leq r<s<k}
 \frac1{s-r}\sum_{g\in I_{r,s}(\boldsymbol b)}X^g
 =\sum_{g=0}^{u/2-1}X^g
 \quad\text{in }\mathbb Q[\mathbb Z_u],
\end{equation}
where $X^g$ is the basis element corresponding to $g\in\mathbb Z_u$, with $X^gX^h=X^{g+h}$. The weighted identity~\eqref{eq:pldf-group-ring}, with exponents read modulo $u$, is the defining condition for a perfect $(u,k,1)$-layered difference family (see \cite[Chapter VI.3]{bjh} and \cite{LFWZ}). The DIF definition additionally prescribes a partition by distinct integer intervals and the multiplicity of each interval. These are the properties used in the construction below.
\end{Remark}

Counting interval occurrences in a $(u,k)$-DIF gives
\begin{equation}\label{eq:DIF-count}
 |\mathcal B|\binom{k}{2}=\sum_{h=1}^m|J_h|=\frac u2.
\end{equation}
Thus the number of vectors is $u/(k(k-1))$. In particular, a $(108,4)$-DIF has nine vectors.

\begin{Lemma}\label{lem:108-DIF}
The following nine vectors form a $(108,4)$-DIF:
\[
\begin{array}{lll}
\boldsymbol\beta_1=(0,53,13,36),&\boldsymbol\beta_2=(0,51,8,36),&\boldsymbol\beta_3=(0,41,48,36),\\
\boldsymbol\beta_4=(0,5,45,20),&\boldsymbol\beta_5=(0,47,3,20),&\boldsymbol\beta_6=(0,52,33,20),\\
\boldsymbol\beta_7=(0,10,45,0),&\boldsymbol\beta_8=(0,27,33,0),&\boldsymbol\beta_9=(0,50,30,0).
\end{array}
\]
\end{Lemma}
\begin{proof}
Each of the nine vectors contributes $\binom{4}{2}=6$ pairs of coordinate positions. We group the resulting $54$ pairs by their difference intervals. Table~\ref{tab:intervals} lists the resulting $39$ distinct intervals and every pair producing them. These intervals partition $[0,54)$: there are $27$ of length $1$, nine of length $2$, and three of length $3$. Each interval of length $d$ occurs exactly $d$ times, as required.
\end{proof}

Now,  we present a construction of PDPs based on a DIF.

\begin{Construction}[Candidate blocks from a difference interval family]\label{con:DIF-PDP}
Let $\mathcal B=\{\boldsymbol\beta_1,\ldots,\boldsymbol\beta_n\}$ be a $(u,k)$-DIF. For each $\boldsymbol\beta_j$, choose an auxiliary vector $\boldsymbol\epsilon_j=(\epsilon_{j,0},\ldots,\epsilon_{j,k-1})\in \mathbb Z^k$. Fix an odd integer $w$. For each integer $t\geq3$, define
\begin{equation}\label{eq:bulk-block}
 \boldsymbol f_{j,i}
 =t\boldsymbol\beta_j+i(0,1,\ldots,k-1)+\boldsymbol\epsilon_j,
 \qquad 1\leq j\leq n,\quad 1\leq i\leq t-2.
\end{equation}
Subtract the smallest coordinate of $\boldsymbol f_{j,i}$ from each of its coordinates, and let $F_{j,i}$ be the set of resulting coordinates. This translation preserves all coordinate differences. The sets $F_{j,i}$ are the candidate base blocks for a $(V,k,1)$-PDP, where $V=ut+w$.
\end{Construction}

To determine when these blocks form a $(V,k,1)$-PDP, we examine the differences.
Arrange the distinct intervals in $\mathcal I(\mathcal B)$ as $J_h=[p_h,q_h)$, $1\leq h\leq m$, in increasing order. Then
\[
 p_1=0,\ \ q_h=p_{h+1}\ (1\leq h<m)\ \ \text{ and }\ \ q_m=u/2.
\]
We use $\alpha=(j;r,s)$ to denote the pair of coordinates at positions $r$ and $s$ in $\boldsymbol{\beta}_j$.
Set $E_h=\{\alpha:I_{r,s}(\boldsymbol\beta_j)=J_h\}$ and $d_h=q_h-p_h$. The DIF property gives $|E_h|=d_h$, and all pairs in $E_h$ have positional distance $d_h$.

For $\alpha=(j;r,s)$, let $p_\alpha$ and $q_\alpha$ denote the left and right endpoints, respectively, of the interval $I_{r,s}(\boldsymbol{\beta}_j)$, and let $d_\alpha$ denote its length. Thus
\[
 I_{r,s}(\boldsymbol\beta_j)=[p_\alpha,q_\alpha)\ \text{ and }\ d_\alpha=s-r=q_\alpha-p_\alpha.
\]
Put $\delta_\alpha=\beta_{js}-\beta_{jr}$ and $e_\alpha = \epsilon_{j,s}-\epsilon_{j,r}$, where $\beta_{js}$ (resp. $\epsilon_{j,s}$) is the $s$-th entry of the vector $\boldsymbol\beta_j$ (resp. $\boldsymbol\epsilon_j$). Define the endpoint constants by
\begin{equation}\label{eq:progression-endpoints}
 (\lambda_\alpha,\mu_\alpha)=
 \begin{cases}
 (d_\alpha+e_\alpha,-2d_\alpha+e_\alpha),&\delta_\alpha\geq0,\\
 (2d_\alpha-e_\alpha,-d_\alpha-e_\alpha),&\delta_\alpha<0.
 \end{cases}
\end{equation}

Write $f_{j,i,s}$ for the entry of $\boldsymbol f_{j,i}$ at position $s$.
We consider the oriented difference
$f_{j,i,s}-f_{j,i,r}$ when $\delta_\alpha\geq0$, and $f_{j,i,r}-f_{j,i,s}$ otherwise. If $\delta_\alpha\geq0$, the oriented differences for $\alpha$ are $t\delta_\alpha+id_\alpha+e_\alpha$, $1\leq i\leq t-2$, with endpoints $t\delta_\alpha+d_\alpha+e_\alpha$ and $t(\delta_\alpha+d_\alpha)-2d_\alpha+e_\alpha$. If $\delta_\alpha<0$, they are $-t\delta_\alpha-id_\alpha-e_\alpha$; in increasing order their endpoints are $t(-\delta_\alpha-d_\alpha)+2d_\alpha-e_\alpha$ and $-t\delta_\alpha-d_\alpha-e_\alpha$.
Thus, the oriented differences contributed by $\alpha$, as $i$ varies, form a progression
\begin{equation}\label{eq:pair-progression}
 P_\alpha(t):=[p_\alpha t+\lambda_\alpha,\ q_\alpha t+\mu_\alpha]_{d_\alpha},
 \textrm{ where } [A,B]_d:=\{A,A+d,\ldots,B\}.
\end{equation}

The following theorem ensures that these oriented differences are positive and pairwise distinct under certain conditions.

\begin{Theorem}[PDPs from difference interval families]\label{thm:DIF-PDP}
Let $\mathcal B$ be a $(u,k)$-DIF with $n$ vectors, and choose auxiliary vectors $\boldsymbol\epsilon_j\in\mathbb Z^k$. Use the interval groups $E_h$ and endpoint constants defined above. Let $w$ be an odd integer, and suppose:
\begin{enumerate}[label=\textup{(\roman*)},leftmargin=2.6em]
\item \textbf{Residues for each interval:} for every $h$, the numbers $\lambda_\alpha$, $\alpha\in E_h$, represent all residue classes modulo $d_h$ exactly once.
\item \textbf{Separation of adjacent intervals:} for $1\leq h<m$,
\[
 \max_{\alpha\in E_h}\mu_\alpha
 <\min_{\alpha\in E_{h+1}}\lambda_\alpha.
\]
\item \textbf{The two outer endpoints:}
\[
 \min_{\alpha\in E_1}\lambda_\alpha\geq1,
 \qquad
 \max_{\alpha\in E_m}\mu_\alpha\leq\frac{w-1}{2}.
\]
\end{enumerate}
Then, for every integer $t\geq3$ with $V=ut+w>0$, the normalized blocks $F_{j,i}$ from~\eqref{eq:bulk-block} form a $(V,k,1)$-PDP with $n(t-2)$ blocks. Its leave has size
\begin{equation}\label{eq:leave-size}
 |L|=u+\frac{w-1}{2},
\end{equation}
independent of $t$. 
\end{Theorem}
\begin{proof}
Fix $h$. For each $\alpha\in E_h$, every term of $P_\alpha(t)$ is congruent to $p_ht+\lambda_\alpha$ modulo $d_h$. Since the term $p_h t$ is common to all $\alpha\in E_h$, condition~\textup{(i)} ensures that the progressions $P_\alpha(t)$, $\alpha\in E_h$, are pairwise disjoint.

The largest term in  $\cup_{\alpha \in E_h} P_\alpha(t)$ is $q_ht+\max_{E_h}\mu_\alpha$, whereas the smallest term in $\cup_{\alpha \in E_{h+1}} P_\alpha(t)$ is $p_{h+1}t+\min_{E_{h+1}}\lambda_\alpha$. Since $q_h=p_{h+1}$, condition~\textup{(ii)} ensures that every term in $\cup_{\alpha \in E_h} P_\alpha(t)$  is strictly smaller than every term in $\cup_{\alpha \in E_{h+1}} P_\alpha(t)$ . Repeating this comparison separates all progressions. Since $p_1=0$ and $q_m=u/2$, condition~\textup{(iii)} ensures that every oriented difference lies in $[1,ut/2+(w-1)/2]=[1,(V-1)/2]$.

In particular, every oriented difference is positive, and every block has $k$ distinct coordinates. Translating each block to minimum $0$ preserves its positive differences. All these differences are pairwise distinct across all coordinate pairs and blocks. By~\eqref{eq:DIF-count}, their number is $n\binom{k}{2}(t-2)=\frac u2(t-2)$. Their complement in $[1,(V-1)/2]$ is a leave $L$, proving the PDP assertion. Its size is
\[
 \frac{ut+w-1}{2}-\frac u2(t-2)=u+\frac{w-1}{2}.\qedhere
\]
\end{proof}

\Needspace{12\baselineskip}
\subsection[Some new $(v,\{4,5\},1)$-PDFs]{Some new $(v,\{4,5\},1)$-PDFs}
In this subsection, we apply Construction~\ref{con:DIF-PDP} and Theorem~\ref{thm:DIF-PDP} to construct PDFs.
For all constructions below, take $u=108$, $k=4$, $n=9$, $v=108t+w$, and the DIF of Lemma~\ref{lem:108-DIF}.  The integer $w$ may be negative; later constructions use $w=-3$ and $w=-5$. Write the auxiliary vectors as $\boldsymbol\epsilon_j=(0,a_j,b_j,c_j)$. Since $\beta_{j0}=\epsilon_{j,0}=0$, positivity of the oriented differences from coordinate $0$ makes all other coordinates positive; the blocks in~Construction~\ref{con:DIF-PDP} are already normalized. We then seek auxiliary vectors such that the three conditions of Theorem~\ref{thm:DIF-PDP} are satisfied, and a number of additional base blocks that complete the resulting packing to a PDF.

\begin{Lemma}\label{lem:108t-3_PDF}
For every positive $v\equiv105\pmod{108}$, there is a $(v,\{4,5\},1)$-PDF with one base block of size $5$ and $(v-21)/12$ base blocks of size $4$.
\end{Lemma}
\begin{proof}
A $(105,\{4,5\},1)$-PDF is given in Table \ref{tab:finite-pdf}. 
For the remaining orders write $v=108t-3$, where $t\geq2$. For $t\geq 3$, apply Construction~\ref{con:DIF-PDP} with the DIF of Lemma~\ref{lem:108-DIF} and the following auxiliary vectors $\boldsymbol\epsilon_j=(0,a_j,b_j,c_j)$:
\[
\begin{array}{c|rrrrrrrrr}
j&1&2&3&4&5&6&7&8&9\\\hline
a_j&-2&-2&0&0&-3&-2&0&0&-3\\
b_j&0&0&0&-2&0&0&-1&-1&-2\\
c_j&0&-1&1&-1&0&1&1&2&0\\
\end{array}
\]
These auxiliary vectors satisfy the three conditions of Theorem~\ref{thm:DIF-PDP} with $w=-3$. Hence, for $t\geq3$, the resulting PDP $\mathcal F_0(t)$ has $9t-18$ blocks of size $4$ and a leave of size $106$. For $t=2$, take $\mathcal F_0(2)=\emptyset$, whose leave is $[1,106]$.

For each $t\geq2$, let $\mathcal C(t)$ consist of the following $16$ blocks of size $4$ and one block of size $5$:
{\small\setstretch{1.0}\begin{center}\begin{tabular}{@{}ll@{}}
$\{0,24t,41t-3,47t-4\}$ & $\{0,19t,51t-4,54t-3\}$\\*
$\{0,33t-3,41t-2,48t-4\}$ & $\{0,36t,41t,48t-1\}$\\*
$\{0,20t+1,35t-1,48t\}$ & $\{0,27t,45t-1,50t-3\}$\\*
$\{0,27t-2,32t-3,47t-3\}$ & $\{0,17t,27t-1,44t-3\}$\\*
$\{0,23t-2,36t-2,53t-3\}$ & $\{0,23t,42t-1,53t-2\}$\\*
$\{0,10t-2,35t-2,43t-2\}$ & $\{0,29t-1,41t-1,54t-2\}$\\*
$\{0,11t,44t-2,51t-2\}$ & $\{0,3t,48t-2,51t-3\}$\\*
$\{0,20t,44t-1,52t-2\}$ & $\{0,23t-1,33t-1,52t-3\}$\\*
\multicolumn{2}{@{}l@{}}{$\{0,2,36t+1,39t-2,39t-1\}$}\\
\end{tabular}\end{center}}

It can be verified that $\mathcal F_0(t)\cup\mathcal C(t)$ covers $[1,54t-2]$ exactly once. It has $9t-2=(v-21)/12$ base blocks of size $4$ and one base block of size $5$, as required. In the following, we use the first two difference intervals of the DIF as an example to illustrate how the construction works. The first two distinct difference intervals of the DIF in Lemma~\ref{lem:108-DIF} are $[0,3)$ and $[3,5)$. Their corresponding progressions are, respectively,
\[
 [3,3t-6]_3+c_7,\quad [3,3t-6]_3+c_8,\quad [3,3t-6]_3+c_9,
\]
and
\[
 [3t+2,5t-4]_2+b_5,\qquad [3t+4,5t-2]_2+a_3-c_3.
\]
Since $(c_7,c_8,c_9)=(1,2,0)$ and $(b_5,a_3-c_3)=(0,-1)$, the two groups of progressions cover $[3,3t-4]$ and $[3t+2,5t-3]$, respectively. Their join leaves $3t-3,3t-2,3t-1,3t,3t+1$ uncovered. The block of size $5$ supplies $3t-3$ and $3t-2$, as well as the initial uncovered differences $1$ and $2$. The block $\{0,3t,48t-2,51t-3\}$ supplies $3t-1$ and $3t$, and $\{0,19t,51t-4,54t-3\}$ supplies $3t+1$.
\end{proof}

\begin{Lemma}\label{lem:other-PDF}
For every $v\geq45$ with $v\equiv9,21,33,45,57,69,81,93\pmod{108}$, there is a $(v,\{4,5\},1)$-PDF with one base block of size $5$ and $(v-21)/12$ base blocks of size $4$.
\end{Lemma}
\begin{proof}
For $v=45,57$, use the families in \cite[Lemma 3.17]{gms} and \cite[Example 4.1]{glm}, respectively.
For each $v \in\{69,81,93,117,129,141\}$, there exists a $(v,\{4,5\},1)$-PDF by \cite[Appendix B]{glm}.
It follows from \cite[Appendix A]{wc2010} that a $(153,\{4,5\},1)$-PDF exists. 
Table \ref{tab:finite-pdf} provides a direct construction for a $(v,\{4,5\},1)$-PDF with $v\in\{165,177,189, 201\}$. Note that the above $(v,\{4,5\},1)$-PDFs have one base block of size $5$ and $(v-21)/12$ base blocks of size $4$.

For the remaining orders, write $v=108t+12x+9$, where $t\geq2$ and $0\leq x\leq7$. For $t\geq3$, choose the auxiliary vectors from Table~\ref{tab:big_class_PDF} and apply Theorem~\ref{thm:DIF-PDP} with $w=12x+9$. This gives an initial packing $\mathcal F_0(t)$ with $9t-18$ base blocks of size $4$ and a leave of size $112+6x$. For $t=2$, take $\mathcal F_0(2)=\emptyset$, whose leave is $[1,112+6x]$.

For each $t\geq2$, let $\mathcal C(t)$ be the family of completion blocks listed in Appendix~\ref{Appendix:PDF} for the given $x$. It consists of one base block of size $5$ and $17+x$ base blocks of size $4$. For $t=2$, direct computation shows that the positive differences of $\mathcal C(2)$ cover $[1,112+6x]$ exactly once.
For each $t\geq3$, it has been verified that the positive differences of $\mathcal F_0(t)\cup\mathcal C(t)$ cover $[1,M]$ exactly once, where $M=54t+6x+4$. Thus, for every $t\geq2$, the union is a $(v,\{4,5\},1)$-PDF with one base block of size $5$ and $9t+x-1=(v-21)/12$ base blocks of size $4$.
\end{proof}

\begin{Theorem}\label{thm:(12t+9,{4,5},1)-PDF}
For every $v\equiv9\pmod{12}$ with $v\geq45$, there is a $(v,\{4,5\},1)$-PDF with exactly one base block of size $5$ and $(v-21)/12$ base blocks of size $4$.
\end{Theorem}
\begin{proof}
The nine residue classes modulo $108$ are covered by Lemmas~\ref{lem:108t-3_PDF} and~\ref{lem:other-PDF}.
\end{proof}

The threshold is sharp within this residue class. A family of order $9$ is ruled out by the difference count. A $(21,\{4,5\},1)$-PDF consists of exactly one base block of size $5$, which cannot yield such a PDF \cite[Theorem 4.1]{kt77}. A $(33,\{4,5\},1)$-PDF consists of exactly one base block of size $4$ and one base block of size $5$; exhaustive enumeration of normalized blocks of scope at most $16$ rules it out.

\section{The existence spectrum of PDMs}\label{sec:PDM}
We now turn to the proof of Theorem~\ref{thm:main_PDM(3,v)}. When a perfect difference packing has an empty leave, it is a perfect difference family and yields a PDM$(3,v)$ by Lemma~\ref{lem:PDF->PDM}. In the hole-filling formulation, this is the case of a hole of order $1$. For the nonempty leaves $\{1,2\}$ and $\{r,2r,3r\}$, Lemma~\ref{lem:PDP->PDM} gives incomplete matrices with holes of orders $5$ and $7$, respectively. We fill these holes using the matrices in Example~\ref{eg:PDM(3,5/7)}. Table~\ref{tab:spectrum-route} summarizes how the residue classes modulo $12$ are handled.

\begin{table}[htbp]
\centering\small
\begin{tabular}{@{}cll@{}}
\toprule
$v\pmod{12}$&Input for the infinite range&Matrix hole\\\midrule
$1$&Theorem~\ref{thm:PDM(3,12t+1)}&Previously settled\\
$5$&$(v,4,1)$-PDP with leave $\{1,2\}$&Order $5$\\
$9$&PDF from Section~\ref{sec:PDF}&Order $1$\\
$3,7,11$&PDP with leave $\{r,2r,3r\}$&Order $7$\\\bottomrule
\end{tabular}
\caption{The construction used in each residue class. 
}\label{tab:spectrum-route}
\end{table}

\subsection{$v\equiv5$ or $9\pmod{12}$}\label{subsec:PDM_12t+5}
A result on perfect systems of difference sets gives the first required packing.
\begin{Theorem}[{\cite[Theorem 1.6]{LFWZ}}]\label{thm:PSDS}
A nonempty $(2,1)$-regular $(v,4,1)$-PDP exists if and only if $v\equiv5\pmod{12}$ and $v\geq65$.
\end{Theorem}
\begin{Lemma}\label{lem:PDM_12t+5}
A PDM$(3,v)$ exists for every positive $v\equiv5\pmod{12}$.
\end{Lemma}
\begin{proof}
Order $5$ is covered by Example~\ref{eg:PDM(3,5/7)}. Orders $17$ and $29$ follow from \cite[Example 3.6]{gms} and \cite[Lemma 2.6]{cwf}, respectively. Orders $41$ and $53$ follow from \cite[Lemma 2.6]{wc2010}. For $v\geq65$, combine Theorem~\ref{thm:PSDS}, a TD$(4,4)$ with a parallel class, and Lemma~\ref{lem:PDP->PDM} to obtain an IPDM$(3,v;5,1)$. Fill its hole with a PDM$(3,5)$.
\end{proof}
\begin{Lemma}\label{lem:PDM(3,12t+9)}
A PDM$(3,v)$ exists for every $v>9$ with $v\equiv9\pmod{12}$.
\end{Lemma}
\begin{proof}
Orders $21$ and $33$ follow from \cite[Lemma 2.6]{cwf} and \cite[Lemma 2.6]{wc2010}, respectively. For $v\geq45$, it follows from Theorem~\ref{thm:(12t+9,{4,5},1)-PDF} that a $(v,\{4,5\},1)$-PDF exists. Apply Lemma~\ref{lem:PDF->PDM} with TD$(4,4)$ and TD$(4,5)$ with parallel classes. Hence there is a PDM$(3,v)$ exist for $v\geq45$. This completes the proof.
\end{proof}

\subsection{$v\equiv3$, $7$ or $11\pmod{12}$}\label{subsec:PDM_12t+3/7/11}

To apply Lemma \ref{lem:PDP->PDM}, the main input for $v\equiv3$, $7$ or $11\pmod{12}$ is a perfect difference packing with a leave $\{r,2r,3r\}$.
\begin{Lemma}\label{lem:PDP_12t+3/7/11}
For each row of the following table and every $v\geq v_0$ with $v\equiv y\pmod{12}$, there is a positive integer $r=r(v)$ and a $(3,r)$-regular $(v,K,1)$-PDP:
\[
\begin{array}{c|c|c}
y&v_0&K\\\hline
3&207&\{4,5\}\\
7&211&\{4\}\\
11&227&\{4,5\}
\end{array}
\]
\end{Lemma}
\begin{proof}
Table \ref{tab:finite-pdp} gives $(3,r)$-regular $(v,K,1)$-PDPs with $(v,r)=(207,34),(227,37),(239,39)$. Write $v=108t+12x+y$ with $t\geq2$, using the following parameters. Note that the final PDPs contain $z_5$ base blocks of size $5$ and $9t + x + z_4$ base blocks of size $4$.
\[
\begin{array}{c|c|c|r|r}
y&x\text{ range}&\text{first }v&z_5&z_4\\\hline
3&0,\ldots,8&219&1&-2\\
7&-1,\ldots,7&211&0&0\\
11&2,\ldots,10&251&2&-3
\end{array}
\]
For $t\geq3$, choose the auxiliary vectors for $y=3,7,11$ from Tables~\ref{tab:big_class_PDP_12t+3/7/11}, \ref{tab:auxiliary7}, and~\ref{tab:auxiliary11}, respectively. These vectors satisfy the conditions of Theorem~\ref{thm:DIF-PDP} with $w=12x+y$, including $w=-5$ when $(y,x)=(7,-1)$. The theorem gives an initial packing $\mathcal F_0(t)$ with $9t-18$ base blocks of size $4$. For $t=2$, take $\mathcal F_0(2)=\emptyset$.

For each $t\geq2$, let $\mathcal C(t)$ be the family of completion blocks listed in Appendix~\ref{Appendix:PDP} for the given $(y,x)$. It consists of $18+x+z_4$ base blocks of size $4$ and $z_5$ base blocks of size $5$. Set $M=(v-1)/2=54t+6x+(y-1)/2$ and $L=\{r,2r,3r\}$, where
\begin{equation}\label{eq:leave-step}
r=\begin{cases}
18t+2x,&y=3,\\
15t+10,&(y,x)=(7,5),\\
18t+2x+1,&\text{otherwise}.
\end{cases}
\end{equation}

For $t=2$, direct computation verifies that the positive differences of $\mathcal C(2)$ cover $[1,M]\setminus L$ exactly once and no other integers. 
For each $t\geq3$, it has been verified that the positive differences of $\mathcal F_0(t)\cup\mathcal C(t)$ cover $[1,M]\setminus L$ exactly once. Thus, for every $t\geq2$, the union is a $(3,r)$-regular $(v,K,1)$-PDP with $9t+x+z_4$ base blocks of size $4$ and $z_5$ base blocks of size $5$.
\end{proof}

\begin{Lemma}\label{lem:PDM_12t+3_7_11}
A PDM$(3,v)$ exists for every $v\geq7$, $v\neq11$, with $v\equiv3,7,11\pmod{12}$.
\end{Lemma}
\begin{proof}
The known small-order results give a PDM$(3,v)$ for every odd $5\leq v\leq199$ with $v\notin\{9,11\}$ by \cite[Theorem 2.10]{wc2010}. It follows from \cite[Theorem 2.4]{cwf} that if a PDM$(3,v_1)$ and a PDM$(3,v_2)$ exist, then a PDM$(3,v_1v_2)$ exists. The product construction also gives orders $203=7\cdot29$ and $215=5\cdot43$. Let

\begin{equation}\label{eq:first_v0}
 v_0=\begin{cases}
 207,&v\equiv3\pmod{12},\\
 211,&v\equiv7\pmod{12},\\
 227,&v\equiv11\pmod{12}.
 \end{cases}
\end{equation}
For $v\geq v_0$, combine Lemma~\ref{lem:PDP_12t+3/7/11}, a TD$(4,4)$ and TD$(4,5)$ with a parallel class, and Lemma~\ref{lem:PDP->PDM} to obtain an IPDM$(3,v;7,r)$. Fill its hole with a PDM$(3,7)$.
\end{proof}

\begin{proof}[Proof of Theorem~\ref{thm:main_PDM(3,v)}]
For every odd $v\geq5$ with $v\notin\{9,11\}$, the six residue classes modulo $12$ are covered by Theorem~\ref{thm:PDM(3,12t+1)} and Lemmas~\ref{lem:PDM_12t+5}, \ref{lem:PDM(3,12t+9)}, and~\ref{lem:PDM_12t+3_7_11}. Conversely, $N(3)=2$ by the row bound stated in the introduction, and $N(9)=N(11)=2$ by \cite[Theorem 2.10]{wc2010}. These are exactly the excluded odd orders in the stated domain.
\end{proof}
\section{Applications}\label{sec:application}

\subsection{Perfect systems of difference sets}
An \emph{$(m,k,c)$-perfect system of difference sets} (PSDS) is a family of $m$ sets of nonnegative integers, each of size $k$, whose positive differences cover every element of
\[
 [c,c-1+m\tbinom{k}{2}]
\]
exactly once. Here $c\geq1$ is the \emph{threshold}. These systems were studied in connection with antenna arrays \cite{bkt,bbr}. For $k=4$, the necessary condition $m\geq2c-1$ was proved in \cite[Proposition 2.1]{bkt}.
Laufer conjectured that this bound is attained for every threshold except $c=2$; see \cite{Rogers}.
\begin{Conjecture}\label{conj:laufer_conj}
There is a $(2c-1,4,c)$-PSDS for all $c\geq 1$, except $c=2$.
\end{Conjecture}

The following theorem solves Laufer's conjecture.

\begin{Theorem}\label{thm:PSDS_critical}
For every integer $c\geq1$ with $c\not=2$, there exists a $(2c-1,4,c)$-PSDS.
\end{Theorem}
\begin{proof}
The family $\{\{0,1,4,6\}\}$ forms a $(1,4,1)$-PSDS. It follows from Table \ref{tab:finite-psds} that a $(2c-1,4,c)$-PSDS exists for each $c\in\{5,6\}$. For every integer $c\geq3$ with $c\notin\{5,6\}$, put $v=2c-1$. By Theorem~\ref{thm:main_PDM(3,v)}, take a PDM$(3,v)$, $D=(d_{ij})$. For $1\leq j\leq v$, form
\[
 B_j=\{0,\ v+d_{1j},\ 4v+d_{2j},\ 6v+d_{3j}\}.
\]
All four coordinates are increasing, since each $d_{ij}\in I_v$. As $j$ varies, the six types of positive differences cover
\[
 v+I_v,\quad 2v+I_v,\quad 3v+I_v,\quad
 4v+I_v,\quad5v+I_v,\quad6v+I_v
\]
once each, by the row and row-difference properties of $D$. These six intervals are disjoint and consecutive, and their union is
\[
 [(v+1)/2,(13v-1)/2]=[c,13c-7].
\]
This interval has $6v$ elements, so the $v=2c-1$ blocks give the required PSDS.
\end{proof}

For other perfect difference packings, we apply a similar recursive construction to obtain perfect difference packings of larger orders. The following special case of the recursive construction in \cite[Theorem 5.1]{gms} is included with its proof.
\begin{Lemma}\label{lem:PDP->PSDS}
If a $(u,4,1)$-PDP with leave $L$ and a PDM$(3,v)$ exist, then a $(uv,4,1)$-PDP exists with leave
\[
 [1,(v-1)/2]\ \cup\ \bigcup_{\ell\in L}(v\ell+I_v).
\]
Each input base block produces $v$ output base blocks.
\end{Lemma}
\begin{proof}
For a normalized input base block $A=\{0,a_1,a_2,a_3\}$ with $0<a_1<a_2<a_3$, replace it by
\[
 \{0,va_1+d_{1j},va_2+d_{2j},va_3+d_{3j}\},\qquad 1\leq j\leq v.
\]
Every positive difference $\ell$ of $A$ is replaced by $v\ell+I_v$. Distinct integers $\ell$ give disjoint consecutive intervals, so the difference packing property and the stated leave follow.
\end{proof}
\begin{Theorem}\label{thm:PSDS_large_leave}
Let $v\geq5$ be odd with $v\notin\{9,11\}$.
\begin{enumerate}[label=\textup{(\arabic*)}]
\item For $u\equiv1\pmod{12}$, $u\geq13$, and $u\notin\{25,37\}$, there exists a $(v(u-1)/12,4,(v+1)/2)$-PSDS.
\item For $u\equiv5\pmod{12}$ and $u\geq65$, there exists a $(v(u-5)/12,4,(5v+1)/2)$-PSDS.
\end{enumerate}
\end{Theorem}

\begin{proof}
By Theorem~\ref{thm:main_PDM(3,v)}, a PDM$(3,v)$ exists.

For part~\textup{(1)}, let $\mathcal F$ be a $(u,4,1)$-PDF given by \cite[Theorem 1.3]{LFWZ}. Since $\mathcal F$ has an empty leave, Lemma~\ref{lem:PDP->PSDS} yields a $(uv,4,1)$-PDP with leave $[1,(v-1)/2]$. Its positive differences therefore cover $[(v+1)/2,(uv-1)/2]$ exactly once. Each of the $(u-1)/12$ base blocks of $\mathcal F$ produces $v$ base blocks, giving a $(v(u-1)/12,4,(v+1)/2)$-PSDS.

For part~\textup{(2)}, let $\mathcal F$ be a $(u,4,1)$-PDP with leave $\{1,2\}$, as given by Theorem~\ref{thm:PSDS}. By Lemma~\ref{lem:PDP->PSDS}, the resulting $(uv,4,1)$-PDP has leave
$$
[1,(v-1)/2]\cup(v+I_v)\cup(2v+I_v)=[1,(5v-1)/2].
$$
Its positive differences therefore cover $[(5v+1)/2,(uv-1)/2]$ exactly once. Each of the $(u-5)/12$ base blocks of $\mathcal F$ produces $v$ base blocks, giving a $(v(u-5)/12,4,(5v+1)/2)$-PSDS.
\end{proof}


\subsection{Difference triangle sets and nonconstant-weight strict optical orthogonal code}
An \emph{$(n,\{k_1,\ldots,k_n\})$-difference triangle set} (DTS) is a family of sets $T_i$ with $|T_i|=k_i+1$ such that the positive differences taken within its blocks are pairwise distinct over the entire family. We normalize each set as
\[
 T_i=\{0=a_{i0}<a_{i1}<\cdots<a_{i,k_i}\}.
\]
The \emph{scope} is $m(\mathcal T)=\max_i a_{i,k_i}$, and $M(n,\{k_1,\ldots,k_n\})$ is the minimum scope over all normalized $(n,\{k_1,\ldots,k_n\})$-DTSs. A DTS attaining the minimum $M(n,\{k_1,\ldots,k_n\})$ is called \emph{optimal}; see \cite{s07} for the constant-size setting. Repetitions in $\{k_1,\ldots,k_n\}$ are recorded with multiplicities, so $\{3^{n-1},4\}$ means $n-1$ sets of size $4$ and one set of size $5$.
\begin{Theorem}\label{thm:dts}
For every $n\geq3$,
\[
 M(n,\{3^{n-1},4\})=6n+4.
\]
\end{Theorem}
\begin{proof}
The blocks give $6(n-1)+10=6n+4$ distinct positive differences, each at most the scope. Hence the scope is at least $6n+4$. Apply Theorem~\ref{thm:(12t+9,{4,5},1)-PDF} with $v=12n+9$. The resulting PDF has exactly $n-1$ base blocks of size $4$ and one base block of size $5$, and its positive differences are $[1,6n+4]$. It therefore attains the lower bound.
\end{proof}
The small values are $M(1,\{4\})=11$ and $M(2,\{3,4\})=17$. Witnesses are, respectively,
\[
 \{0,1,4,9,11\},\qquad
 \big\{\{0,1,7,16\},\{0,3,5,13,17\}\big\}.
\]
The lower bounds follow from the nonexistence at scopes $10$ and $16$ recorded at the end of Section~\ref{sec:PDF}.

We next translate scopes into code lengths. A binary codeword $\boldsymbol c_i$ of length $\ell$ and weight $w_i$ is represented by its support
$S_i=\{1=s_{i1}<\cdots<s_{i,w_i}\}$. Its \emph{internal slot distances} are
\[
 d_{i;jk}=s_{ik}-s_{ij}-1\qquad(1\leq j<k\leq w_i).
\]
In a \emph{nonconstant-weight strict optical orthogonal code} (NCW-SOOC) with correlation parameter $1$, these distances are distinct both within and between codewords, and the length satisfies $\ell\geq2D+3$, where $D=\max_i(s_{i,w_i}-2)$ \cite{zhang05}. A code is \emph{perfect} if its length is the minimum possible for its specified number of codewords and weight multiset.
\begin{Lemma}[{\cite[Theorem 4.5]{syw}}]\label{lem:DTS=NCW-SOOC}
The minimum length of an NCW-SOOC with weight multiset $\{k_1+1,\ldots,k_n+1\}$ is $2M(n,\{k_1,\ldots,k_n\})+1$.
\end{Lemma}
\begin{proof}
Translate each normalized DTS block by $1$ to obtain a codeword support. All internal slot distances are the positive differences minus $1$, and $D=m(\mathcal T)-1$. The minimum permissible length is therefore $2m(\mathcal T)+1$. Conversely, subtracting $1$ from each support gives a normalized DTS, so minimizing in either formulation gives the same value.
\end{proof}
\begin{Theorem}\label{thm:NCW-SOOC}
For every $n\geq3$, there is a perfect $(12n+9,\{4^{n-1},5\},1)$-NCW-SOOC with $n$ codewords: $n-1$ of weight $4$ and one of weight $5$. The minimum length for this weight multiset is exactly $12n+9$.
\end{Theorem}
\begin{proof}
Combine Theorem~\ref{thm:dts} with Lemma~\ref{lem:DTS=NCW-SOOC}.
\end{proof}

\subsection{Perfect geometric orthogonal codes}\label{subsec:GOC}
Geometric orthogonal codes model translated point patterns with limited overlap \cite{dw,swt22,wcftw}. An \emph{$(v\times u,K,1)$-geometric orthogonal code} (GOC) is a collection $\mathcal C$ of subsets of $[0,v-1]\times[0,u-1]$, with sizes in $K$, such that
\[
 |A\cap(B+\boldsymbol s)|\leq1
\]
for distinct $A,B\in\mathcal C$ and every translation $\boldsymbol s\in\mathbb Z^2$, and for $A=B$ and every nonzero translation. Here $B+\boldsymbol s=\{\boldsymbol b+\boldsymbol s:\boldsymbol b\in B\}$.
For a point set $B$, let
\[
 \Delta B=\{\boldsymbol a-\boldsymbol b:\boldsymbol a,\boldsymbol b\in B,\ \boldsymbol a\neq\boldsymbol b\}
\]
be its directed difference multiset. The overlap condition is equivalent to no difference being repeated in $\biguplus_{B\in\mathcal C}\Delta B$. The code is \emph{perfect} if this multiset is exactly
$(I_{2v-1}\times I_{2u-1})\setminus\{(0,0)\}$.

For positive odd $n,m$, a \emph{generalized $(n\times m,K,1)$-PDP} is a family $\mathcal F$ of subsets of $I_n\times I_m$, with sizes in $K$, whose directed difference multiset has multiplicities at most $1$ and is supported in $(I_n\times I_m)\setminus\{(0,0)\}$. Its {\em leave} is the set complement in $I_n\times I_m$, including $(0,0)$. It is a \emph{generalized PDF} if this leave is just $\{(0,0)\}$. The support restriction is part of the definition.
\begin{Lemma}[{\cite[Lemma 6.1]{swt22}}]\label{lem:GOC=GPDF}
A perfect $(v\times u,K,1)$-GOC is equivalent to a generalized $((2v-1)\times(2u-1),K,1)$-PDF.
\end{Lemma}
Indeed, the difference support bounds the coordinate spans of each block by $v-1$ and $u-1$. Translating blocks independently places them in the code rectangle, without changing their differences.

We recall two constructions for generalized PDFs. Let $S$ be a set of $h$ group labels, and let $\mathcal A$ be a family of subsets of $S\times I_m$, with sizes in $K$. Put
\[
 \Delta_{ij}(\mathcal A)=\biguplus_{B\in\mathcal A}
 \{x-y:(i,x),(j,y)\in B,\ (i,x)\neq(j,y)\}.
\]
The family is a \emph{$K$-semi-perfect group divisible design} (SPGDD) of type $m^h$ if $\Delta_{ij}(\mathcal A)=I_m$ for $i\neq j$ and is empty for $i=j$. Replacing $I_m$ by $I_m\setminus\{0\}$ gives a \emph{$K$-semi-perfect modified group divisible design} (SPMGDD) of type $m^h$.
\begin{Lemma}[{\cite[Constructions 3.1 and 3.2]{swt22}}]\label{lem:PDP->GPDP}
Suppose that an $(n,K,1)$-PDF, an $L$-SPGDD of type $m^k$ for each $k\in K$, and an $(m,L,1)$-PDF exist. Then a generalized $(n\times m,L,1)$-PDF exists.
\end{Lemma}
\begin{proof}
Replace each block of the first PDF by an SPGDD whose group labels are its entries. This covers exactly $(I_n\setminus\{0\})\times I_m$. Place the second PDF 
to cover $\{0\}\times(I_m\setminus\{0\})$.
\end{proof}
\begin{Lemma}[{\cite[Construction 3.3]{swt22}}]\label{lem:PDF->SPMGDD}
If an $(m,K,1)$-PDF and an $L$-MGDD of type $k^h$ for each $k\in K$ exist, then an $L$-SPMGDD of type $m^h$ exists. In this construction each PDF block of size $k$ is replaced by the blocks of the chosen MGDD of type $k^h$.
\end{Lemma}

A PDM$(3,m)$, $D=(d_{ij})$, supplies a $4$-SPGDD of type $m^4$ directly: define
\begin{equation}\label{eq:PDM-SPGDD}
 B_j=\{(0,0),(1,d_{1j}),(2,d_{2j}),(3,d_{3j})\}
 \ \text{ and } \ \mathcal A=\{B_j:1\leq j\leq m\}.
\end{equation}
The four group labels are $0,1,2,3$, and the PDM conditions give all the required group-pair differences.
\begin{Theorem}\label{thm:GPDF_12t+9_12t+9}
Let $m\equiv9\pmod{12}$ with $m\geq45$.
\begin{enumerate}[label=\textup{(\arabic*)}]
\item If $n\equiv1\pmod{12}$, $n\geq13$, and $n\notin\{25,37\}$, there is a generalized $(n\times m,\{4,5\},1)$-PDF with one base block of size $5$ and $(nm-21)/12$ base blocks of size $4$.
\item If $n\equiv9\pmod{12}$ and $n\geq45$, there is a generalized $(n\times m,\{4,5\},1)$-PDF with $22$ base blocks of size $5$ and $(nm-441)/12$ base blocks of size $4$.
\end{enumerate}
Consequently, perfect $(v\times u,\{4,5\},1)$-GOCs exist when $u\equiv5\pmod6$, $u\geq23$, and either
\[
 \begin{cases}
 v\equiv1\pmod6,\ v\geq7,\ v\notin\{13,19\},&\text{in part \textup{(1)}},\\
 v\equiv5\pmod6,\ v\geq23,&\text{in part \textup{(2)}}.
 \end{cases}
\]
Their weight counts are those above after setting $n=2v-1$ and $m=2u-1$.
\end{Theorem}
\begin{proof}
A PDM$(3,m)$ exists by Theorem~\ref{thm:main_PDM(3,v)}, and hence so does the $4$-SPGDD of type $m^4$ in~\eqref{eq:PDM-SPGDD}.
For part~\textup{(1)}, use an $(n,4,1)$-PDF from \cite[Theorem 1.3]{LFWZ}, and fill the PDF of order $m$ with one base block of size $5$ from Theorem~\ref{thm:(12t+9,{4,5},1)-PDF}. Lemma~\ref{lem:PDP->GPDP} gives the generalized PDF. Only the last PDF contributes a base block of size $5$.

For part~\textup{(2)}, a $4$-MGDD of type $4^5$ exists by Lemma~\ref{lem:4-MGDD}, and a $5$-MGDD of type $5^5$ exists by \cite[Lemma 4.1]{aa}. Apply Lemma~\ref{lem:PDF->SPMGDD} to the PDF of order $m$ with one base block of size $5$. This yields a $\{4,5\}$-SPMGDD of type $m^5$. Adjoin the single block $S\times\{0\}$, where $|S|=5$, to obtain an SPGDD of type $m^5$.

Now use a PDF of order $n$ with one base block of size $5$ as the perfect difference family in Lemma~\ref{lem:PDP->GPDP}, using this SPGDD of type $m^5$ for its base block of size $5$ and the $4$-SPGDD for each base block of size $4$. We fill the remaining vertical differences with the PDF of order $m$.
The $5$-MGDD of type $5^5$ has $20$ blocks, by counting its covered pairs. Thus the SPGDD of type $m^5$ has $21$ base blocks of size $5$, and the hole-filling PDF adds one more. This gives $22$ in total. In both parts, counting directed differences gives
$12b_4+20b_5=nm-1$, which yields the stated numbers $b_4$.
Finally, Lemma~\ref{lem:GOC=GPDF} with $n=2v-1$ and $m=2u-1$ gives the GOCs.
\end{proof}
\section{Concluding remarks}\label{sec:conluding}

We have determined the existence spectrum of three-row perfect difference matrices: for every odd integer $v\geq3$, a PDM$(3,v)$ exists if and only if $v\notin\{3,9,11\}$. A key ingredient in the proof is Theorem~\ref{thm:DIF-PDP}, which gives explicit sufficient conditions for constructing perfect difference packings from difference interval families. A difference interval family groups the differences into arithmetic progressions, while the auxiliary vectors assign distinct residue classes within each group and separate adjacent groups. Additional base blocks then cover the remaining differences, apart from those in the prescribed leave.

The existence spectrum, together with the explicit constructions for the small thresholds, settles Laufer's conjecture. The perfect difference families with exactly one block of size $5$ give a different set of applications. For every $n\geq3$, they yield the minimum scope $6n+4$ for difference triangle sets with $n-1$ blocks of size $4$ and one block of size $5$, and the minimum length $12n+9$ for nonconstant-weight strict optical orthogonal codes with the corresponding weight multiset. These families also serve as ingredients in the construction of perfect geometric orthogonal codes with prescribed weight distributions.

Three-row perfect difference matrices can also be used to construct block interleavers for higher-order staircase codes. Reducing a PDM$(3,v)$ modulo $v$ and adjoining a zero row gives a four-row cyclic difference matrix, which yields a $(5,v)$-net. In the construction of Shehadeh et al.~\cite[Definition~10]{SKSK25}, this net can be used with $M=4$ and $S/L=v$. For example, the PDM$(3,207)$ constructed in this paper yields a $(5,207)$-net with five parallel classes, each consisting of $207$ lines. Combining this net with the $(10,4)$-DTS in \cite[Appendix~C]{SKSK25} and a suitable component code gives a higher-order staircase code with $L=10$, $M=4$, and $S=10\cdot207=2070$. For $M=4$, the modular-ring and finite-field constructions in \cite{SKSK25} do not apply at net order $207$, although a net with the same parameters can also be obtained from a known four-row cyclic difference matrix~\cite{zfw}.


Two natural questions arise from these results. First, for which odd orders $v$ does a four-row perfect difference matrix exist? The complete spectrum for three rows provides a starting point, but the additional row imposes further pairwise difference constraints.

Second, can we construct a $(v,\{4,5\},1)$-PDF with exactly two blocks of size $5$ for every sufficiently large $v\equiv5\pmod{12}$? If $b_4$ and $b_5$ denote the numbers of blocks of sizes $4$ and $5$, respectively, then $6b_4+10b_5=(v-1)/2$. For $v\equiv5\pmod{12}$, this forces $b_5\equiv2\pmod3$, so two is the smallest possible number of blocks of size $5$.


\clearpage
\begin{appendices}
\section{The difference intervals of the (108,4)-DIF}\label{app:intervals}
For each difference interval, the table lists its length $d$ and the coordinate pairs $\alpha=(j;r,s)$.
The distinct intervals $[p,q)$ partition $[0,54)$, and each row lists exactly $d=q-p$ coordinate pairs. The interval endpoints and listed coordinate pairs therefore verify the DIF conditions in Lemma~\ref{lem:108-DIF}.

{\small
\setstretch{1.0}
\setlength{\tabcolsep}{6pt}
\renewcommand{\arraystretch}{1.0}
\begin{longtable}{@{}llllllllll@{}}
\caption{\texorpdfstring{Difference intervals for Lemma \ref{lem:108-DIF}.}{Difference intervals for Lemma 108-DIF}}
\label{tab:intervals}\\
\toprule
Interval $[p,q)$ & $d$ & \multicolumn{3}{l}{Pairs $\alpha$} &
Interval $[p,q)$ & $d$ & \multicolumn{3}{l}{Pairs $\alpha$}\\\midrule
\endfirsthead
\caption[]{\texorpdfstring{Difference intervals for Theorem~\ref{thm:DIF-PDP}. (continued)}{Difference intervals for Theorem DIF-PDP (continued)}}\\
\toprule
Interval $[p,q)$ & $d$ & \multicolumn{3}{l}{Pairs $\alpha$ and constant $\lambda_\alpha$} &
Interval $[p,q)$ & $d$ & \multicolumn{3}{l}{Pairs $\alpha$ and constant $\lambda_\alpha$}\\\midrule
\endhead
\midrule
\multicolumn{10}{r}{\emph{Continued on the next page}}\\
\endfoot
\bottomrule
\endlastfoot

$[0,3)$   & $3$ & $(7;0,3)$ & $(8;0,3)$ & $(9;0,3)$ & $[29,30)$ & $1$ & $(9;2,3)$ & & \\
$[3,5)$   & $2$ & $(3;1,3)$ & $(5;0,2)$ & & $[30,32)$ & $2$ & $(6;1,3)$ & $(9;0,2)$ & \\
$[5,6)$   & $1$ & $(4;0,1)$ & & & $[32,33)$ & $1$ & $(8;2,3)$ & & \\
$[6,7)$   & $1$ & $(8;1,2)$ & & & $[33,35)$ & $2$ & $(6;0,2)$ & $(8;0,2)$ & \\
$[7,8)$   & $1$ & $(3;1,2)$ & & & $[35,36)$ & $1$ & $(7;1,2)$ & & \\
$[8,10)$  & $2$ & $(2;0,2)$ & $(7;1,3)$ & & $[36,39)$ & $3$ & $(1;0,3)$ & $(2;0,3)$ & $(3;0,3)$\\
$[10,11)$ & $1$ & $(7;0,1)$ & & & $[39,40)$ & $1$ & $(1;1,2)$ & & \\
$[11,12)$ & $1$ & $(3;2,3)$ & & & $[40,41)$ & $1$ & $(4;1,2)$ & & \\
$[12,13)$ & $1$ & $(6;2,3)$ & & & $[41,42)$ & $1$ & $(3;0,1)$ & & \\
$[13,15)$ & $2$ & $(1;0,2)$ & $(2;1,3)$ & & $[42,43)$ & $1$ & $(2;1,2)$ & & \\
$[15,17)$ & $2$ & $(1;1,3)$ & $(4;1,3)$ & & $[43,44)$ & $1$ & $(5;1,2)$ & & \\
$[17,18)$ & $1$ & $(5;2,3)$ & & & $[44,45)$ & $1$ & $(7;2,3)$ & & \\
$[18,19)$ & $1$ & $(6;1,2)$ & & & $[45,47)$ & $2$ & $(4;0,2)$ & $(7;0,2)$ & \\
$[19,20)$ & $1$ & $(9;1,2)$ & & & $[47,48)$ & $1$ & $(5;0,1)$ & & \\
$[20,23)$ & $3$ & $(4;0,3)$ & $(5;0,3)$ & $(6;0,3)$ & $[48,50)$ & $2$ & $(3;0,2)$ & $(9;1,3)$ & \\
$[23,24)$ & $1$ & $(1;2,3)$ & & & $[50,51)$ & $1$ & $(9;0,1)$ & & \\
$[24,25)$ & $1$ & $(4;2,3)$ & & & $[51,52)$ & $1$ & $(2;0,1)$ & & \\
$[25,27)$ & $2$ & $(5;1,3)$ & $(8;1,3)$ & & $[52,53)$ & $1$ & $(6;0,1)$ & & \\
$[27,28)$ & $1$ & $(8;0,1)$ & & & $[53,54)$ & $1$ & $(1;0,1)$ & & \\
$[28,29)$ & $1$ & $(2;2,3)$ & & & & & & & \\

\end{longtable}
}

\section{Auxiliary vectors}\label{app:auxiliary}
Each triple is $(a_j,b_j,c_j)$ in $\boldsymbol\epsilon_j=(0,a_j,b_j,c_j)$. The vector index $j$ is shown next to each triple. The DIF of Lemma~\ref{lem:108-DIF} is used throughout. The auxiliary vectors have integer entries and are independent of $t$.
{\small\setstretch{1.0}\setlength{\tabcolsep}{4pt}\renewcommand{\arraystretch}{1.0}
\begin{longtable}{@{}c *{6}{c l}@{}}
\caption{Auxiliary vectors for $v=108t+12x+9$ in Section~\ref{sec:PDF}.}\label{tab:big_class_PDF}\\
\toprule
$x$ & $j$ & $(a_j,b_j,c_j)$ & $j$ & $(a_j,b_j,c_j)$ & $j$ & $(a_j,b_j,c_j)$ & $j$ & $(a_j,b_j,c_j)$ & $j$ & $(a_j,b_j,c_j)$ & $j$ & $(a_j,b_j,c_j)$ \\
\midrule
\endfirsthead
\caption[]{Auxiliary vectors for $v=108t+12x+9$ in Section~\ref{sec:PDF}. (continued)}\\
\toprule
$x$ & $j$ & $(a_j,b_j,c_j)$ & $j$ & $(a_j,b_j,c_j)$ & $j$ & $(a_j,b_j,c_j)$ & $j$ & $(a_j,b_j,c_j)$ & $j$ & $(a_j,b_j,c_j)$ & $j$ & $(a_j,b_j,c_j)$ \\
\midrule
\endhead
\midrule
\multicolumn{13}{r}{\emph{Continued on the next page}}\\
\endfoot
\bottomrule
\endlastfoot

$0$  & $1$ & $(3,1,4)$ & $2$ & $(3,1,3)$ & $3$ & $(2,2,2)$ & $4$ & $(1,3,1)$ & $5$ & $(3,1,2)$ & $6$ & $(4,3,3)$ \\
     & $7$ & $(0,2,0)$ & $8$ & $(1,2,1)$ & $9$ & $(3,2,2)$ & & & & & & \\
\addlinespace[3pt]

$1$  & $1$ & $(9,3,8)$ & $2$ & $(9,2,7)$ & $3$ & $(7,7,6)$ & $4$ & $(0,7,4)$ & $5$ & $(8,2,5)$ & $6$ & $(8,5,3)$ \\
     & $7$ & $(1,6,0)$ & $8$ & $(3,4,1)$ & $9$ & $(8,6,2)$ & & & & & & \\
\addlinespace[3pt]

$2$  & $1$ & $(15,5,13)$ & $2$ & $(14,4,12)$ & $3$ & $(12,13,11)$ & $4$ & $(2,12,7)$ & $5$ & $(14,2,8)$ & $6$ & $(15,9,6)$ \\
     & $7$ & $(1,11,0)$ & $8$ & $(6,8,1)$ & $9$ & $(14,10,2)$ & & & & & & \\
\addlinespace[3pt]

$3$  & $1$ & $(22,8,17)$ & $2$ & $(21,4,16)$ & $3$ & $(17,20,15)$ & $4$ & $(3,18,9)$ & $5$ & $(20,3,10)$ & $6$ & $(21,13,8)$ \\
     & $7$ & $(3,17,0)$ & $8$ & $(10,12,1)$ & $9$ & $(21,14,2)$ & & & & & & \\
\addlinespace[3pt]

$4$  & $1$ & $(28,8,21)$ & $2$ & $(27,5,20)$ & $3$ & $(20,26,19)$ & $4$ & $(3,24,11)$ & $5$ & $(25,2,12)$ & $6$ & $(27,17,10)$ \\
     & $7$ & $(4,23,0)$ & $8$ & $(13,16,1)$ & $9$ & $(27,16,2)$ & & & & & & \\
\addlinespace[3pt]

$5$  & $1$ & $(34,10,26)$ & $2$ & $(34,8,27)$ & $3$ & $(27,32,25)$ & $4$ & $(5,30,14)$ & $5$ & $(30,3,15)$ & $6$ & $(34,22,13)$ \\
     & $7$ & $(5,29,0)$ & $8$ & $(17,21,1)$ & $9$ & $(33,22,2)$ & & & & & & \\
\addlinespace[3pt]

$6$  & $1$ & $(40,12,27)$ & $2$ & $(39,8,28)$ & $3$ & $(31,38,29)$ & $4$ & $(3,35,17)$ & $5$ & $(36,3,16)$ & $6$ & $(39,26,15)$ \\
     & $7$ & $(7,34,0)$ & $8$ & $(20,25,1)$ & $9$ & $(39,25,2)$ & & & & & & \\
\addlinespace[3pt]

$7$  & $1$ & $(46,13,32)$ & $2$ & $(45,9,33)$ & $3$ & $(36,43,34)$ & $4$ & $(2,38,17)$ & $5$ & $(41,3,19)$ & $6$ & $(45,30,18)$ \\
     & $7$ & $(9,39,1)$ & $8$ & $(25,31,2)$ & $9$ & $(43,28,3)$ & & & & & & \\
\addlinespace[3pt]

\end{longtable}}

{\small\setstretch{1.0}\setlength{\tabcolsep}{4pt}\renewcommand{\arraystretch}{1.0}
\begin{longtable}{@{}c *{6}{c l}@{}}
\caption{Auxiliary vectors for $v=108t+12x+3$ in Lemma~\ref{lem:PDP_12t+3/7/11}.}\label{tab:big_class_PDP_12t+3/7/11}\\
\toprule
$x$ & $j$ & $(a_j,b_j,c_j)$ & $j$ & $(a_j,b_j,c_j)$ & $j$ & $(a_j,b_j,c_j)$ & $j$ & $(a_j,b_j,c_j)$ & $j$ & $(a_j,b_j,c_j)$ & $j$ & $(a_j,b_j,c_j)$ \\
\midrule
\endfirsthead
\caption[]{Auxiliary vectors for $v=108t+12x+3$ in Lemma~\ref{lem:PDP_12t+3/7/11}. (continued)}\\
\toprule
$x$ & $j$ & $(a_j,b_j,c_j)$ & $j$ & $(a_j,b_j,c_j)$ & $j$ & $(a_j,b_j,c_j)$ & $j$ & $(a_j,b_j,c_j)$ & $j$ & $(a_j,b_j,c_j)$ & $j$ & $(a_j,b_j,c_j)$ \\
\midrule
\endhead
\midrule
\multicolumn{13}{r}{\emph{Continued on the next page}}\\
\endfoot
\bottomrule
\endlastfoot

$0$ & $1$ & $(1,1,2)$ & $2$ & $(1,0,3)$ & $3$ & $(1,1,1)$ & $4$ & $(1,1,1)$ & $5$ & $(1,1,2)$ & $6$ & $(1,1,0)$ \\
    & $7$ & $(1,2,2)$ & $8$ & $(1,2,3)$ & $9$ & $(1,2,1)$ & & & & & & \\
\addlinespace[3pt]

$1$ & $1$ & $(6,2,5)$ & $2$ & $(5,2,4)$ & $3$ & $(3,4,3)$ & $4$ & $(0,4,2)$ & $5$ & $(5,1,1)$ & $6$ & $(6,5,3)$ \\
    & $7$ & $(1,5,0)$ & $8$ & $(4,4,1)$ & $9$ & $(5,4,2)$ & & & & & & \\
\addlinespace[3pt]

$2$ & $1$ & $(12,4,9)$ & $2$ & $(11,3,8)$ & $3$ & $(7,10,7)$ & $4$ & $(1,9,5)$ & $5$ & $(10,1,4)$ & $6$ & $(12,8,6)$ \\
    & $7$ & $(2,8,0)$ & $8$ & $(6,7,1)$ & $9$ & $(11,7,2)$ & & & & & & \\
\addlinespace[3pt]

$3$ & $1$ & $(18,7,14)$ & $2$ & $(17,4,13)$ & $3$ & $(12,16,12)$ & $4$ & $(1,14,6)$ & $5$ & $(15,1,7)$ & $6$ & $(18,12,8)$ \\
    & $7$ & $(3,15,0)$ & $8$ & $(8,11,1)$ & $9$ & $(17,11,2)$ & & & & & & \\
\addlinespace[3pt]

$4$ & $1$ & $(24,8,19)$ & $2$ & $(23,5,18)$ & $3$ & $(18,22,17)$ & $4$ & $(3,20,9)$ & $5$ & $(21,2,10)$ & $6$ & $(24,15,11)$ \\
    & $7$ & $(4,19,0)$ & $8$ & $(11,14,1)$ & $9$ & $(23,14,2)$ & & & & & & \\
\addlinespace[3pt]

$5$ & $1$ & $(30,10,23)$ & $2$ & $(29,6,22)$ & $3$ & $(24,30,24)$ & $4$ & $(2,26,12)$ & $5$ & $(26,1,11)$ & $6$ & $(30,20,13)$ \\
    & $7$ & $(5,25,0)$ & $8$ & $(17,21,1)$ & $9$ & $(29,18,2)$ & & & & & & \\
\addlinespace[3pt]

$6$ & $1$ & $(36,11,25)$ & $2$ & $(36,7,26)$ & $3$ & $(28,34,27)$ & $4$ & $(2,31,14)$ & $5$ & $(32,2,13)$ & $6$ & $(36,24,15)$ \\
    & $7$ & $(6,30,0)$ & $8$ & $(19,23,1)$ & $9$ & $(35,22,2)$ & & & & & & \\
\addlinespace[3pt]

$7$ & $1$ & $(42,12,30)$ & $2$ & $(42,8,31)$ & $3$ & $(32,39,32)$ & $4$ & $(3,36,18)$ & $5$ & $(38,3,17)$ & $6$ & $(42,28,19)$ \\
    & $7$ & $(8,37,1)$ & $8$ & $(22,27,2)$ & $9$ & $(41,26,3)$ & & & & & & \\
\addlinespace[3pt]

$8$ & $1$ & $(48,15,36)$ & $2$ & $(46,8,34)$ & $3$ & $(36,44,35)$ & $4$ & $(4,39,19)$ & $5$ & $(43,4,20)$ & $6$ & $(48,31,21)$ \\
    & $7$ & $(8,40,1)$ & $8$ & $(24,30,2)$ & $9$ & $(46,28,3)$ & & & & & & \\
\addlinespace[3pt]
\end{longtable}}

{\small\setstretch{1.0}\setlength{\tabcolsep}{4pt}\renewcommand{\arraystretch}{1.0}
\begin{longtable}{@{}c *{6}{c l}@{}}
\caption{Auxiliary vectors for $v=108t+12x+7$ in Lemma~\ref{lem:PDP_12t+3/7/11}.}\label{tab:auxiliary7}\\
\toprule
$x$ & $j$ & $(a_j,b_j,c_j)$ & $j$ & $(a_j,b_j,c_j)$ & $j$ & $(a_j,b_j,c_j)$ & $j$ & $(a_j,b_j,c_j)$ & $j$ & $(a_j,b_j,c_j)$ & $j$ & $(a_j,b_j,c_j)$ \\
\midrule
\endfirsthead
\caption[]{Auxiliary vectors for $v=108t+12x+7$ in Lemma~\ref{lem:PDP_12t+3/7/11}. (continued)}\\
\toprule
$x$ & $j$ & $(a_j,b_j,c_j)$ & $j$ & $(a_j,b_j,c_j)$ & $j$ & $(a_j,b_j,c_j)$ & $j$ & $(a_j,b_j,c_j)$ & $j$ & $(a_j,b_j,c_j)$ & $j$ & $(a_j,b_j,c_j)$ \\
\midrule
\endhead
\midrule
\multicolumn{13}{r}{\emph{Continued on the next page}}\\
\endfoot
\bottomrule
\endlastfoot

$-1$ & $1$ & $(-2,0,0)$ & $2$ & $(-2,0,-1)$ & $3$ & $(0,0,1)$ & $4$ & $(0,-2,-1)$ & $5$ & $(-3,0,0)$ & $6$ & $(-2,0,1)$ \\
     & $7$ & $(0,-1,1)$ & $8$ & $(0,-1,2)$ & $9$ & $(-3,-2,0)$ & & & & & & \\
\addlinespace[3pt]

$0$  & $1$ & $(3,1,4)$ & $2$ & $(3,1,3)$ & $3$ & $(2,2,2)$ & $4$ & $(1,3,1)$ & $5$ & $(3,1,2)$ & $6$ & $(4,3,3)$ \\
     & $7$ & $(0,2,0)$ & $8$ & $(1,2,1)$ & $9$ & $(3,2,2)$ & & & & & & \\
\addlinespace[3pt]

$1$  & $1$ & $(9,3,8)$ & $2$ & $(9,2,7)$ & $3$ & $(7,7,6)$ & $4$ & $(0,7,4)$ & $5$ & $(8,2,5)$ & $6$ & $(8,5,3)$ \\
     & $7$ & $(1,6,0)$ & $8$ & $(3,4,1)$ & $9$ & $(8,6,2)$ & & & & & & \\
\addlinespace[3pt]

$2$  & $1$ & $(15,5,13)$ & $2$ & $(14,4,12)$ & $3$ & $(12,13,11)$ & $4$ & $(2,12,7)$ & $5$ & $(14,2,8)$ & $6$ & $(15,9,6)$ \\
     & $7$ & $(1,11,0)$ & $8$ & $(6,8,1)$ & $9$ & $(14,10,2)$ & & & & & & \\
\addlinespace[3pt]

$3$  & $1$ & $(22,8,17)$ & $2$ & $(21,4,16)$ & $3$ & $(17,20,15)$ & $4$ & $(3,18,9)$ & $5$ & $(20,3,10)$ & $6$ & $(21,13,8)$ \\
     & $7$ & $(3,17,0)$ & $8$ & $(10,12,1)$ & $9$ & $(21,14,2)$ & & & & & & \\
\addlinespace[3pt]

$4$  & $1$ & $(28,9,21)$ & $2$ & $(28,5,20)$ & $3$ & $(20,26,19)$ & $4$ & $(3,24,11)$ & $5$ & $(25,2,12)$ & $6$ & $(27,17,10)$ \\
     & $7$ & $(4,23,0)$ & $8$ & $(13,16,1)$ & $9$ & $(27,16,2)$ & & & & & & \\
\addlinespace[3pt]

$5$  & $1$ & $(34,10,26)$ & $2$ & $(34,8,27)$ & $3$ & $(27,32,25)$ & $4$ & $(5,30,14)$ & $5$ & $(30,3,15)$ & $6$ & $(34,22,13)$ \\
     & $7$ & $(5,29,0)$ & $8$ & $(17,21,1)$ & $9$ & $(33,22,2)$ & & & & & & \\
\addlinespace[3pt]

$6$  & $1$ & $(39,11,27)$ & $2$ & $(39,8,29)$ & $3$ & $(29,36,28)$ & $4$ & $(2,33,15)$ & $5$ & $(35,2,16)$ & $6$ & $(39,26,17)$ \\
     & $7$ & $(8,34,1)$ & $8$ & $(20,25,2)$ & $9$ & $(38,25,3)$ & & & & & & \\
\addlinespace[3pt]

$7$  & $1$ & $(45,13,32)$ & $2$ & $(45,9,33)$ & $3$ & $(35,43,34)$ & $4$ & $(4,39,18)$ & $5$ & $(41,2,17)$ & $6$ & $(45,29,19)$ \\
     & $7$ & $(9,40,1)$ & $8$ & $(25,30,2)$ & $9$ & $(43,27,3)$ & & & & & & \\
\addlinespace[3pt]
\end{longtable}}
{\small\setstretch{1.0}\setlength{\tabcolsep}{4pt}\renewcommand{\arraystretch}{1.0}
\begin{longtable}{@{}c *{6}{c l}@{}}
\caption{Auxiliary vectors for $v=108t+12x+11$ in Lemma~\ref{lem:PDP_12t+3/7/11}.}\label{tab:auxiliary11}\\
\toprule
$x$ & $j$ & $(a_j,b_j,c_j)$ & $j$ & $(a_j,b_j,c_j)$ & $j$ & $(a_j,b_j,c_j)$ & $j$ & $(a_j,b_j,c_j)$ & $j$ & $(a_j,b_j,c_j)$ & $j$ & $(a_j,b_j,c_j)$ \\
\midrule
\endfirsthead
\caption[]{Auxiliary vectors for $v=108t+12x+11$ in Lemma~\ref{lem:PDP_12t+3/7/11}. (continued)}\\
\toprule
$x$ & $j$ & $(a_j,b_j,c_j)$ & $j$ & $(a_j,b_j,c_j)$ & $j$ & $(a_j,b_j,c_j)$ & $j$ & $(a_j,b_j,c_j)$ & $j$ & $(a_j,b_j,c_j)$ & $j$ & $(a_j,b_j,c_j)$ \\
\midrule
\endhead
\midrule
\multicolumn{13}{r}{\emph{Continued on the next page}}\\
\endfoot
\bottomrule
\endlastfoot

$2$  & $1$ & $(16,6,13)$ & $2$ & $(15,3,12)$ & $3$ & $(12,14,11)$ & $4$ & $(3,14,7)$ & $5$ & $(14,2,8)$ & $6$ & $(15,10,6)$ \\
     & $7$ & $(2,13,0)$ & $8$ & $(8,11,1)$ & $9$ & $(15,10,2)$ & & & & & & \\
\addlinespace[3pt]

$3$  & $1$ & $(22,8,17)$ & $2$ & $(21,4,16)$ & $3$ & $(16,20,15)$ & $4$ & $(3,19,9)$ & $5$ & $(20,2,10)$ & $6$ & $(21,14,8)$ \\
     & $7$ & $(3,18,0)$ & $8$ & $(10,13,1)$ & $9$ & $(21,14,2)$ & & & & & & \\
\addlinespace[3pt]

$4$  & $1$ & $(28,10,21)$ & $2$ & $(27,5,20)$ & $3$ & $(24,28,22)$ & $4$ & $(3,24,11)$ & $5$ & $(25,3,13)$ & $6$ & $(28,19,12)$ \\
     & $7$ & $(4,23,0)$ & $8$ & $(14,18,1)$ & $9$ & $(27,17,2)$ & & & & & & \\
\addlinespace[3pt]

$5$  & $1$ & $(34,10,26)$ & $2$ & $(34,7,27)$ & $3$ & $(27,33,25)$ & $4$ & $(2,29,13)$ & $5$ & $(30,3,15)$ & $6$ & $(34,23,14)$ \\
     & $7$ & $(7,30,1)$ & $8$ & $(18,22,2)$ & $9$ & $(33,21,3)$ & & & & & & \\
\addlinespace[3pt]

$6$  & $1$ & $(40,12,28)$ & $2$ & $(40,8,29)$ & $3$ & $(32,38,30)$ & $4$ & $(2,34,15)$ & $5$ & $(35,3,16)$ & $6$ & $(40,26,17)$ \\
     & $7$ & $(8,35,1)$ & $8$ & $(22,27,2)$ & $9$ & $(38,24,3)$ & & & & & & \\
\addlinespace[3pt]

$7$  & $1$ & $(46,12,33)$ & $2$ & $(45,9,34)$ & $3$ & $(37,45,35)$ & $4$ & $(3,39,19)$ & $5$ & $(41,5,21)$ & $6$ & $(45,30,20)$ \\
     & $7$ & $(9,40,1)$ & $8$ & $(23,29,2)$ & $9$ & $(43,28,3)$ & & & & & & \\
\addlinespace[3pt]

$8$  & $1$ & $(52,15,38)$ & $2$ & $(51,9,37)$ & $3$ & $(40,48,36)$ & $4$ & $(4,44,21)$ & $5$ & $(45,3,20)$ & $6$ & $(52,34,22)$ \\
     & $7$ & $(10,45,2)$ & $8$ & $(27,33,3)$ & $9$ & $(51,33,4)$ & & & & & & \\
\addlinespace[3pt]

$9$  & $1$ & $(58,17,42)$ & $2$ & $(57,11,41)$ & $3$ & $(45,54,43)$ & $4$ & $(5,50,24)$ & $5$ & $(54,5,25)$ & $6$ & $(57,37,23)$ \\
     & $7$ & $(12,51,2)$ & $8$ & $(31,38,3)$ & $9$ & $(57,35,4)$ & & & & & & \\
\addlinespace[3pt]

$10$ & $1$ & $(64,20,47)$ & $2$ & $(63,12,46)$ & $3$ & $(51,61,48)$ & $4$ & $(6,55,26)$ & $5$ & $(58,6,27)$ & $6$ & $(63,40,25)$ \\
     & $7$ & $(13,56,2)$ & $8$ & $(33,41,3)$ & $9$ & $(62,39,4)$ & & & & & & \\
\addlinespace[3pt]

\end{longtable}}

\section{Explicit constructions of PDFs, PDPs and PSDSs for small values of $v$}\label{Appendix:small-PDF}
Table \ref{tab:finite-pdf} provides $(v,\{4,5\},1)$-PDFs needed in Section~\ref{sec:PDF} for $v\in\{105,165,177,189,201\}$. Each family below has one base block of size $5$ and $(v-21)/12$ base blocks of size $4$. Its positive differences are $[1,(v-1)/2]$.

{\small\setstretch{1.0}\setlength{\tabcolsep}{4pt}\renewcommand{\arraystretch}{1.0}
\begin{longtable}{@{}l *{5}{l}@{}}
\caption{$(v,\{4,5\},1)$-PDFs for $v\in\{105,165,177,189,201\}$.}\label{tab:finite-pdf}\\
\toprule
\multicolumn{6}{c}{Normalized base blocks}\\
\midrule
\endhead
\midrule
\multicolumn{6}{r}{\emph{Continued on the next page}}\\
\endfoot
\bottomrule
\endlastfoot

\multicolumn{6}{@{}l@{}}{\textbf{Order $v=105$}}\\*\addlinespace[2pt]
\multicolumn{6}{@{}l@{}}{$\{0,22,23,32,43\}$}\\*
$\{0,7,26,51\}$ & $\{0,16,31,49\}$ & $\{0,3,27,39\}$ & $\{0,2,30,47\}$ & $\{0,5,40,46\}$ & $\{0,4,38,52\}$\\*
$\{0,8,37,50\}$ & & & & & \\
\addlinespace[5pt]

\multicolumn{6}{@{}l@{}}{\textbf{Order $v=165$}}\\*\addlinespace[2pt]
\multicolumn{6}{@{}l@{}}{$\{0,30,38,51,74\}$}\\*
$\{0,77,78,80\}$ & $\{0,5,69,73\}$ & $\{0,42,48,79\}$ & $\{0,18,59,70\}$ & $\{0,19,66,76\}$ & $\{0,17,62,71\}$\\*
$\{0,29,63,75\}$ & $\{0,26,61,81\}$ & $\{0,28,53,67\}$ & $\{0,32,56,72\}$ & $\{0,33,60,82\}$ & $\{0,15,58,65\}$\\
\addlinespace[5pt]

\multicolumn{6}{@{}l@{}}{\textbf{Order $v=177$}}\\*\addlinespace[2pt]
\multicolumn{6}{@{}l@{}}{$\{0,26,60,69,88\}$}\\*
$\{0,84,85,87\}$ & $\{0,5,76,80\}$ & $\{0,59,65,82\}$ & $\{0,33,53,83\}$ & $\{0,25,64,72\}$ & $\{0,22,63,74\}$\\*
$\{0,21,66,78\}$ & $\{0,29,67,77\}$ & $\{0,16,56,70\}$ & $\{0,32,68,81\}$ & $\{0,27,58,73\}$ & $\{0,44,51,86\}$\\*
$\{0,24,61,79\}$ & & & & & \\
\addlinespace[5pt]

\multicolumn{6}{@{}l@{}}{\textbf{Order $v=189$}}\\*\addlinespace[2pt]
\multicolumn{6}{@{}l@{}}{$\{0,14,22,43,80\}$}\\*
$\{0,90,91,94\}$ & $\{0,33,84,89\}$ & $\{0,20,69,82\}$ & $\{0,39,77,92\}$ & $\{0,35,45,79\}$ & $\{0,16,75,81\}$\\*
$\{0,26,50,73\}$ & $\{0,32,74,86\}$ & $\{0,40,71,88\}$ & $\{0,18,78,85\}$ & $\{0,9,70,72\}$ & $\{0,41,68,93\}$\\*
$\{0,30,76,87\}$ & $\{0,28,64,83\}$ & & & & \\
\addlinespace[5pt]

\multicolumn{6}{@{}l@{}}{\textbf{Order $v=201$}}\\*\addlinespace[2pt]
\multicolumn{6}{@{}l@{}}{$\{0,12,15,53,76\}$}\\*
$\{0,2,95,96\}$ & $\{0,32,68,87\}$ & $\{0,48,65,99\}$ & $\{0,16,79,89\}$ & $\{0,30,84,90\}$ & $\{0,35,72,97\}$\\*
$\{0,24,74,81\}$ & $\{0,46,77,85\}$ & $\{0,43,83,92\}$ & $\{0,42,69,98\}$ & $\{0,20,78,91\}$ & $\{0,22,67,88\}$\\*
$\{0,26,59,70\}$ & $\{0,28,75,80\}$ & $\{0,82,86,100\}$ & & & \\
\addlinespace[5pt]
\end{longtable}}

Table \ref{tab:finite-pdp} provides $(3,r)$-regular $(v,\{4,5\},1)$-PDPs needed in Lemma~\ref{lem:PDP_12t+3/7/11} for $(v,r)\in\{(202,34),(227,37), (239,39)\}$. Its positive differences are $[1,(v-1)/2]\setminus\{r,2r,3r\}$.

{\small\setstretch{1.0}\setlength{\tabcolsep}{4pt}\renewcommand{\arraystretch}{1.0}
\begin{longtable}{@{}l *{4}{l}@{}}
\caption{$(3,r)$-regular $(v,\{4,5\},1)$-PDPs for $(v,r)\in\{(202,34),(227,37), (239,39)\}$.}\label{tab:finite-pdp}\\
\toprule
\multicolumn{5}{c}{Normalized base blocks}\\
\midrule
\endfirsthead
\caption[]{$(3,r)$-regular $(v,\{4,5\},1)$-PDPs for $(v,r)\in\{(202,34),(227,37), (239,39)\}$. (continued)}\\
\toprule
\multicolumn{5}{c}{Normalized base blocks}\\
\midrule
\endhead
\midrule
\multicolumn{5}{r}{\emph{Continued on the next page}}\\
\endfoot
\bottomrule
\endlastfoot

\multicolumn{5}{@{}l@{}}{\textbf{Order $v=207$}; leave $\{34,68,102\}$}\\*\addlinespace[2pt]
\multicolumn{5}{@{}l@{}}{$\{0,11,24,78,100\}$}\\*
$\{0,74,75,103\}$ & $\{0,4,92,94\}$ & $\{0,57,60,97\}$ & $\{0,31,87,95\}$ & $\{0,38,83,93\}$\\*
$\{0,48,81,99\}$ & $\{0,16,82,96\}$ & $\{0,36,71,101\}$ & $\{0,23,72,84\}$ & $\{0,17,79,86\}$\\*
$\{0,43,70,85\}$ & $\{0,50,59,91\}$ & $\{0,52,77,98\}$ & $\{0,19,58,63\}$ & $\{0,47,53,73\}$\\
\addlinespace[5pt]

\multicolumn{5}{@{}l@{}}{\textbf{Order $v=227$}; leave $\{37,74,111\}$}\\*\addlinespace[2pt]
\multicolumn{5}{@{}l@{}}{$\{0,21,59,70,88\}\ \ \{0,19,53,80,108\}$}\\*
$\{0,42,82,102\}$ & $\{0,90,112,113\}$ & $\{0,5,103,105\}$ & $\{0,57,63,109\}$ & $\{0,45,92,99\}$\\*
$\{0,31,72,96\}$ & $\{0,48,78,104\}$ & $\{0,25,91,106\}$ & $\{0,50,62,94\}$ & $\{0,68,71,107\}$\\*
$\{0,16,85,95\}$ & $\{0,13,77,86\}$ & $\{0,33,76,84\}$ & $\{0,14,97,101\}$ & $\{0,35,93,110\}$\\
\addlinespace[5pt]

\multicolumn{5}{@{}l@{}}{\textbf{Order $v=239$}; leave $\{39,78,117\}$}\\*\addlinespace[2pt]
\multicolumn{5}{@{}l@{}}{$\{0,19,24,40,108\}\ \ \{0,17,76,90,102\}$}\\*
$\{0,18,104,112\}$ & $\{0,96,97,119\}$ & $\{0,69,75,116\}$ & $\{0,30,91,101\}$ & $\{0,54,110,114\}$\\*
$\{0,42,80,95\}$ & $\{0,34,92,99\}$ & $\{0,36,88,113\}$ & $\{0,33,83,115\}$ & $\{0,49,100,111\}$\\*
$\{0,72,81,118\}$ & $\{0,45,74,109\}$ & $\{0,44,87,107\}$ & $\{0,48,103,105\}$ & $\{0,67,70,98\}$\\*
$\{0,27,93,106\}$ & & & & \\
\addlinespace[5pt]
\end{longtable}}

Table \ref{tab:finite-psds} provides $(2c-1,4,c)$-PSDSs needed in Theorem \ref{thm:PSDS_critical} for $c\in\{5,6\}$. Its positive differences are $[c,13c-7]$.

{\small\setstretch{1.0}\setlength{\tabcolsep}{4pt}\renewcommand{\arraystretch}{1.0}
\begin{longtable}{@{}l *{5}{l}@{}}
\caption{$(2c-1,4,c)$-PSDSs for $c\in\{5,6\}$.}\label{tab:finite-psds}\\
\toprule
\multicolumn{6}{c}{Normalized base blocks}\\
\midrule
\endfirsthead
\caption[]{A $(2c-1,4,c)$-PSDS for $c\in\{5,6\}$. (continued)}\\
\toprule
\multicolumn{6}{c}{Normalized base blocks}\\
\midrule
\endhead
\midrule
\multicolumn{6}{r}{\emph{Continued on the next page}}\\
\endfoot
\bottomrule
\endlastfoot

\multicolumn{6}{@{}l@{}}{\textbf{$c=5$}}\\*\addlinespace[2pt]
$\{0,  19, 49, 54 \}$ & $\{0,  16, 40, 52 \}$ & $\{0,  20, 47, 58 \}$ & $\{0,  21, 44, 53 \}$ & $\{0,  22, 48, 55 \}$ & $\{0,  13, 42, 50 \}$\\*
$\{0,  17, 45, 51 \}$ & $\{0,  18, 43, 57 \}$ & $\{0,  15, 46, 56 \}$ & & & \\
\addlinespace[5pt]

\multicolumn{6}{@{}l@{}}{\textbf{$c=6$}}\\*\addlinespace[2pt]
$\{0,  24, 60, 66 \}$ & $\{0,  19, 57, 65 \}$ & $\{0,  27, 58, 67 \}$ & $\{0,  26, 56, 70 \}$ & $\{0,  18, 52, 63 \}$ & $\{0,  25, 53, 68 \}$\\*
$\{0,  21, 54, 71 \}$ & $\{0,  22, 59, 69 \}$ & $\{0,  20, 49, 61 \}$ & $\{0,  16, 51, 64 \}$ & $\{0,  23, 55, 62 \}$ & \\
\addlinespace[5pt]

\end{longtable}}

\section{Completion base blocks for the PDFs}\label{Appendix:PDF}
For $v=108t+12x+9$, $0\leq x\leq7$, add the following base blocks to the family~\eqref{eq:bulk-block}, using Table~\ref{tab:big_class_PDF}. Each completion has one base block of size $5$ and $17+x$ base blocks of size $4$. All formulas hold for $t\geq2$, and the final leave is empty. The case $x=-1$ is displayed in Lemma~\ref{lem:108t-3_PDF}.
{\small\setstretch{1.0}\setlength{\tabcolsep}{5pt}\renewcommand{\arraystretch}{1.0}
\begin{longtable}{@{}lll@{}}
\caption{Completion base blocks for Lemma~\ref{lem:other-PDF}.}\label{tab:completion-pdf}\\
\toprule \multicolumn{3}{c}{Normalized base blocks; $t\geq2$}\\\midrule
\endfirsthead
\caption[]{Completion base blocks for Lemma~\ref{lem:other-PDF}. (continued)}\\
\toprule \multicolumn{3}{c}{Normalized base blocks; $t\geq2$}\\\midrule
\endhead
\midrule\multicolumn{3}{r}{\emph{Continued on the next page}}\\
\endfoot
\bottomrule\endlastfoot
\multicolumn{3}{@{}l@{}}{\textbf{Case $x=0$}}\\*\addlinespace[2pt]
\multicolumn{3}{@{}l@{}}{$\{0,6t,11t-1,23t-1,41t+1\}$}\\*
$\{0,24t+2,44t+3,47t\}$ & $\{0,17t-2,42t+1,50t+1\}$ & $\{0,8t+2,47t+1,47t+2\}$\\*
$\{0,27t,50t,50t+2\}$ & $\{0,19t+2,47t+3,52t+4\}$ & $\{0,23t+3,36t+3,53t+3\}$\\*
$\{0,13t+2,45t+2,48t+2\}$ & $\{0,27t+1,30t+3,40t+2\}$ & $\{0,25t+2,28t,48t+3\}$\\*
$\{0,33t+1,41t+2,52t+2\}$ & $\{0,15t+1,43t+3,51t+2\}$ & $\{0,36t+2,43t+2,54t+3\}$\\*
$\{0,10t,39t+1,42t+2\}$ & $\{0,20t+2,35t+2,52t+3\}$ & $\{0,15t-1,51t+3,54t+2\}$\\*
$\{0,6t+1,45t+3,50t+3\}$ & $\{0,24t+3,42t+3,54t+4\}$ & \\
\addlinespace[5pt]
\multicolumn{3}{@{}l@{}}{\textbf{Case $x=1$}}\\*\addlinespace[2pt]
\multicolumn{3}{@{}l@{}}{$\{0,20t+2,27t+2,47t+5,50t+7\}$}\\*
$\{0,2,35t+4,35t+5\}$ & $\{0,30t+7,47t+8,53t+7\}$ & $\{0,13t+3,28t+4,36t+4\}$\\*
$\{0,8t+1,44t+7,47t+4\}$ & $\{0,18t+2,51t+7,54t+10\}$ & $\{0,11t,47t+7,50t+5\}$\\*
$\{0,13t+4,41t+6,52t+8\}$ & $\{0,15t+2,39t+6,44t+6\}$ & $\{0,13t+2,45t+6,53t+9\}$\\*
$\{0,17t+2,40t+6,50t+6\}$ & $\{0,19t+3,39t+7,47t+6\}$ & $\{0,25t+3,42t+6,50t+8\}$\\*
$\{0,20t+5,43t+7,53t+8\}$ & $\{0,23t+3,48t+7,51t+8\}$ & $\{0,36t+5,51t+9,54t+8\}$\\*
$\{0,30t+4,42t+7,45t+7\}$ & $\{0,12t+2,30t+6,41t+7\}$ & $\{0,42t+8,48t+8,54t+9\}$\\
\addlinespace[5pt]
\multicolumn{3}{@{}l@{}}{\textbf{Case $x=2$}}\\*\addlinespace[2pt]
\multicolumn{3}{@{}l@{}}{$\{0,2,30t+11,41t+12,47t+14\}$}\\*
$\{0,36t+13,39t+11,47t+13\}$ & $\{0,30t+10,33t+7,53t+15\}$ & $\{0,20t+4,35t+6,47t+9\}$\\*
$\{0,35t+10,52t+14,52t+15\}$ & $\{0,20t+7,28t+7,43t+10\}$ & $\{0,8t+1,47t+10,50t+12\}$\\*
$\{0,12t+2,39t+8,47t+11\}$ & $\{0,29t+9,39t+10,52t+13\}$ & $\{0,13t+5,48t+13,54t+14\}$\\*
$\{0,12t+4,41t+11,44t+12\}$ & $\{0,25t+7,36t+9,54t+15\}$ & $\{0,18t+5,43t+13,54t+16\}$\\*
$\{0,23t+8,48t+14,51t+13\}$ & $\{0,23t+6,36t+10,51t+14\}$ & $\{0,20t+5,25t+5,43t+12\}$\\*
$\{0,17t+2,50t+11,53t+14\}$ & $\{0,30t+8,33t+8,50t+14\}$ & $\{0,28t+6,35t+7,43t+11\}$\\*
$\{0,5t+2,45t+12,50t+13\}$ &  & \\
\addlinespace[5pt]
\multicolumn{3}{@{}l@{}}{\textbf{Case $x=3$}}\\*\addlinespace[2pt]
\multicolumn{3}{@{}l@{}}{$\{0,13t+7,24t+9,36t+14,53t+21\}$}\\*
$\{0,2,35t+12,35t+13\}$ & $\{0,30t+15,33t+12,53t+20\}$ & $\{0,8t+3,47t+15,50t+19\}$\\*
$\{0,24t+10,41t+14,47t+16\}$ & $\{0,36t+17,39t+15,47t+20\}$ & $\{0,13t+8,36t+16,41t+17\}$\\*
$\{0,11t+5,43t+17,50t+18\}$ & $\{0,25t+12,42t+18,52t+21\}$ & $\{0,13t+6,41t+16,54t+21\}$\\*
$\{0,24t+8,44t+18,47t+17\}$ & $\{0,25t+10,45t+17,52t+20\}$ & $\{0,8t+4,47t+18,50t+21\}$\\*
$\{0,15t+6,43t+18,50t+20\}$ & $\{0,30t+13,40t+15,45t+18\}$ & $\{0,3t+2,51t+21,54t+22\}$\\*
$\{0,18t+8,30t+14,47t+19\}$ & $\{0,19t+8,30t+12,48t+21\}$ & $\{0,11t+6,36t+15,44t+17\}$\\*
$\{0,18t+6,33t+13,36t+13\}$ & $\{0,28t+11,48t+20,53t+22\}$ & \\
\addlinespace[5pt]
\multicolumn{3}{@{}l@{}}{\textbf{Case $x=4$}}\\*\addlinespace[2pt]
\multicolumn{3}{@{}l@{}}{$\{0,3t+1,39t+19,47t+24,50t+26\}$}\\*
$\{0,24t+14,47t+21,47t+22\}$ & $\{0,28t+13,36t+19,39t+16\}$ & $\{0,32t+14,39t+17,52t+26\}$\\*
$\{0,7t+5,39t+21,42t+19\}$ & $\{0,24t+13,44t+24,51t+26\}$ & $\{0,43t+23,50t+27,53t+26\}$\\*
$\{0,17t+6,35t+15,42t+21\}$ & $\{0,23t+9,42t+20,53t+28\}$ & $\{0,18t+11,36t+21,51t+27\}$\\*
$\{0,28t+12,28t+14,39t+18\}$ & $\{0,23t+11,33t+15,48t+24\}$ & $\{0,24t+12,27t+12,39t+20\}$\\*
$\{0,15t+7,45t+24,50t+25\}$ & $\{0,17t+7,50t+24,53t+27\}$ & $\{0,13t+8,43t+24,48t+27\}$\\*
$\{0,17t+8,40t+21,45t+23\}$ & $\{0,17t+9,42t+23,47t+23\}$ & $\{0,19t+12,48t+26,54t+28\}$\\*
$\{0,17t+10,40t+20,52t+27\}$ & $\{0,19t+10,42t+22,48t+25\}$ & $\{0,13t+7,43t+22,54t+27\}$\\
\addlinespace[5pt]
\multicolumn{3}{@{}l@{}}{\textbf{Case $x=5$}}\\*\addlinespace[2pt]
\multicolumn{3}{@{}l@{}}{$\{0,12t+10,23t+15,29t+19,47t+30\}$}\\*
$\{0,3t-3,39t+22,39t+24\}$ & $\{0,24t+17,27t+15,47t+27\}$ & $\{0,17t+7,35t+19,47t+28\}$\\*
$\{0,23t+11,53t+33,53t+34\}$ & $\{0,24t+16,41t+24,44t+27\}$ & $\{0,12t+8,29t+20,40t+24\}$\\*
$\{0,23t+13,41t+26,52t+34\}$ & $\{0,7t+4,51t+34,54t+33\}$ & $\{0,29t+18,41t+25,48t+30\}$\\*
$\{0,13t+10,45t+30,52t+33\}$ & $\{0,15t+7,48t+29,51t+33\}$ & $\{0,13t+9,40t+25,48t+33\}$\\*
$\{0,17t+10,45t+29,50t+30\}$ & $\{0,17t+11,42t+27,50t+32\}$ & $\{0,27t+17,42t+26,50t+33\}$\\*
$\{0,15t+10,35t+23,50t+31\}$ & $\{0,20t+14,43t+26,48t+31\}$ & $\{0,23t+14,48t+32,51t+32\}$\\*
$\{0,11t+7,43t+28,54t+34\}$ & $\{0,36t+24,41t+27,44t+28\}$ & $\{0,36t+23,39t+25,44t+29\}$\\*
$\{0,10t+5,30t+20,35t+22\}$ &  & \\
\addlinespace[5pt]
\multicolumn{3}{@{}l@{}}{\textbf{Case $x=6$}}\\*\addlinespace[2pt]
\multicolumn{3}{@{}l@{}}{$\{0,25t+22,28t+19,43t+34,48t+35\}$}\\*
$\{0,12t+11,35t+23,35t+25\}$ & $\{0,36t+26,39t+24,47t+33\}$ & $\{0,39t+25,39t+26,52t+38\}$\\*
$\{0,24t+14,39t+28,54t+39\}$ & $\{0,7t+4,47t+32,50t+36\}$ & $\{0,29t+24,48t+37,53t+39\}$\\*
$\{0,10t+6,40t+32,43t+31\}$ & $\{0,12t+12,48t+39,51t+39\}$ & $\{0,7t+7,36t+29,42t+31\}$\\*
$\{0,13t+11,42t+30,53t+40\}$ & $\{0,20t+14,45t+35,50t+38\}$ & $\{0,24t+18,42t+32,53t+38\}$\\*
$\{0,24t+19,41t+31,47t+34\}$ & $\{0,25t+19,45t+34,52t+39\}$ & $\{0,24t+17,35t+26,54t+40\}$\\*
$\{0,33t+24,39t+29,50t+37\}$ & $\{0,19t+15,48t+36,51t+38\}$ & $\{0,32t+25,44t+34,47t+35\}$\\*
$\{0,15t+12,44t+35,50t+39\}$ & $\{0,25t+18,32t+24,40t+31\}$ & $\{0,25t+20,33t+26,43t+33\}$\\*
$\{0,20t+17,44t+33,47t+36\}$ & $\{0,12t+10,40t+30,48t+38\}$ & \\
\addlinespace[5pt]
\multicolumn{3}{@{}l@{}}{\textbf{Case $x=7$}}\\*\addlinespace[2pt]
\multicolumn{3}{@{}l@{}}{$\{0,3,20t+19,23t+18,48t+43\}$}\\*
$\{0,24t+22,47t+36,47t+38\}$ & $\{0,36t+31,39t+29,51t+42\}$ & $\{0,11t+8,41t+36,47t+37\}$\\*
$\{0,7t+5,43t+38,43t+39\}$ & $\{0,15t+16,39t+34,54t+46\}$ & $\{0,8t+10,25t+23,33t+31\}$\\*
$\{0,20t+15,45t+39,50t+40\}$ & $\{0,19t+16,32t+30,51t+45\}$ & $\{0,11t+9,44t+39,50t+41\}$\\*
$\{0,15t+14,30t+29,33t+29\}$ & $\{0,10t+7,39t+31,42t+35\}$ & $\{0,23t+17,35t+29,50t+42\}$\\*
$\{0,32t+27,40t+36,43t+37\}$ & $\{0,6t+5,48t+42,53t+44\}$ & $\{0,12t+11,30t+27,36t+30\}$\\*
$\{0,17t+14,47t+40,53t+46\}$ & $\{0,29t+23,42t+36,54t+45\}$ & $\{0,29t+26,35t+30,52t+45\}$\\*
$\{0,12t+10,41t+35,51t+43\}$ & $\{0,13t+12,45t+38,53t+45\}$ & $\{0,17t+16,44t+38,52t+44\}$\\*
$\{0,40t+34,43t+36,50t+43\}$ & $\{0,20t+17,40t+35,47t+41\}$ & $\{0,24t+21,48t+41,51t+44\}$\\
\addlinespace[5pt]
\end{longtable}}

\section{Completion base blocks for the $(3,r)$-regular PDPs}\label{Appendix:PDP}
For $v=108t+12x+y$, add the listed base blocks to~\eqref{eq:bulk-block}, using the auxiliary vectors for the same $(y,x)$ in Appendix~\ref{app:auxiliary}. The final leave in each case is displayed above its base blocks and is $\{r,2r,3r\}$ with $r$ given in~\eqref{eq:leave-step}. All formulas hold for $t\geq2$.
{\small\setstretch{1.0}\setlength{\tabcolsep}{5pt}\renewcommand{\arraystretch}{1.0}
\begin{longtable}{@{}lll@{}}
\caption{Completion base blocks for $v=108t+12x+3$.}\label{tab:completion-pdp3}\\
\toprule \multicolumn{3}{c}{Normalized base blocks; $t\geq2$}\\\midrule
\endfirsthead
\caption[]{Completion base blocks for $v=108t+12x+3$. (continued)}\\
\toprule \multicolumn{3}{c}{Normalized base blocks; $t\geq2$}\\\midrule
\endhead
\midrule\multicolumn{3}{r}{\emph{Continued on the next page}}\\
\endfoot
\bottomrule\endlastfoot
\multicolumn{3}{@{}l@{}}{\textbf{Case $x=0$}; leave $\{18t,36t,54t\}$}\\*\addlinespace[2pt]
\multicolumn{3}{@{}l@{}}{$\{0,2,39t,42t+2,50t+1\}$}\\*
$\{0,28t+2,28t+3,51t\}$ & $\{0,6t,36t+3,39t+1\}$ & $\{0,17t-1,41t-1,53t+1\}$\\*
$\{0,33t-1,33t+2,48t\}$ & $\{0,20t+1,30t+1,47t-1\}$ & $\{0,19t,43t+1,48t+2\}$\\*
$\{0,27t-1,39t-1,45t\}$ & $\{0,17t+1,30t+2,40t\}$ & $\{0,20t+2,35t+1,45t+2\}$\\*
$\{0,27t+1,47t+1,54t+1\}$ & $\{0,5t-1,50t,53t\}$ & $\{0,17t,42t+1,52t\}$\\*
$\{0,8t,41t,44t+1\}$ & $\{0,23t+1,28t+1,51t+1\}$ & $\{0,41t+1,44t,52t+1\}$\\*
$\{0,15t,35t-1,47t\}$ &  & \\
\addlinespace[5pt]
\multicolumn{3}{@{}l@{}}{\textbf{Case $x=1$}; leave $\{18t+2,36t+4,54t+6\}$}\\*\addlinespace[2pt]
\multicolumn{3}{@{}l@{}}{$\{0,2,25t+6,43t+5,54t+7\}$}\\*
$\{0,27t+4,47t+5,50t+2\}$ & $\{0,39t,39t+1,47t+3\}$ & $\{0,24t+3,42t+3,47t+2\}$\\*
$\{0,23t,48t+5,53t+5\}$ & $\{0,11t+1,44t+6,47t+4\}$ & $\{0,35t+2,42t+2,50t+3\}$\\*
$\{0,24t+2,27t+3,39t+5\}$ & $\{0,20t+3,35t+3,50t+5\}$ & $\{0,25t+3,45t+5,48t+4\}$\\*
$\{0,19t+2,44t+4,51t+5\}$ & $\{0,3t+2,32t+4,35t+4\}$ & $\{0,8t,44t+5,51t+4\}$\\*
$\{0,12t+1,42t+4,52t+5\}$ & $\{0,29t+3,39t+3,52t+6\}$ & $\{0,33t+3,39t+2,52t+4\}$\\*
$\{0,33t+4,39t+4,50t+4\}$ & $\{0,23t+2,41t+3,53t+6\}$ & \\
\addlinespace[5pt]
\multicolumn{3}{@{}l@{}}{\textbf{Case $x=2$}; leave $\{18t+4,36t+8,54t+12\}$}\\*\addlinespace[2pt]
\multicolumn{3}{@{}l@{}}{$\{0,2,20t+6,23t+3,48t+11\}$}\\*
$\{0,11t+3,51t+11,54t+13\}$ & $\{0,8t+4,44t+9,47t+8\}$ & $\{0,23t+2,42t+7,47t+6\}$\\*
$\{0,11t+4,43t+9,50t+9\}$ & $\{0,17t+2,42t+6,50t+8\}$ & $\{0,29t+5,36t+6,47t+7\}$\\*
$\{0,32t+7,35t+5,50t+10\}$ & $\{0,32t+6,43t+8,50t+11\}$ & $\{0,29t+4,41t+7,54t+11\}$\\*
$\{0,8t+3,47t+9,47t+10\}$ & $\{0,23t+4,36t+9,53t+12\}$ & $\{0,19t+4,39t+9,52t+12\}$\\*
$\{0,24t+5,30t+6,53t+11\}$ & $\{0,15t+3,48t+10,51t+10\}$ & $\{0,25t+5,30t+5,35t+6\}$\\*
$\{0,27t+5,42t+9,52t+11\}$ & $\{0,15t+2,42t+8,45t+9\}$ & $\{0,39t+8,45t+8,52t+10\}$\\
\addlinespace[5pt]
\multicolumn{3}{@{}l@{}}{\textbf{Case $x=3$}; leave $\{18t+6,36t+12,54t+18\}$}\\*\addlinespace[2pt]
\multicolumn{3}{@{}l@{}}{$\{0,3t+2,6t,42t+11,50t+16\}$}\\*
$\{0,24t+7,24t+9,47t+12\}$ & $\{0,25t+10,28t+7,48t+14\}$ & $\{0,15t+4,39t+10,47t+13\}$\\*
$\{0,17t+6,52t+17,52t+18\}$ & $\{0,18t+5,47t+15,54t+19\}$ & $\{0,23t+6,36t+13,53t+18\}$\\*
$\{0,33t+10,45t+15,50t+14\}$ & $\{0,15t+6,42t+13,54t+17\}$ & $\{0,25t+8,44t+15,50t+17\}$\\*
$\{0,13t+4,41t+12,52t+16\}$ & $\{0,28t+9,43t+14,48t+15\}$ & $\{0,33t+12,44t+14,50t+15\}$\\*
$\{0,13t+5,32t+11,42t+14\}$ & $\{0,6t+3,30t+11,33t+11\}$ & $\{0,11t+5,40t+13,51t+16\}$\\*
$\{0,32t+10,35t+9,42t+12\}$ & $\{0,8t+4,48t+16,51t+17\}$ & $\{0,23t+7,30t+9,43t+15\}$\\*
$\{0,18t+7,48t+17,53t+17\}$ &  & \\
\addlinespace[5pt]
\multicolumn{3}{@{}l@{}}{\textbf{Case $x=4$}; leave $\{18t+8,36t+16,54t+24\}$}\\*\addlinespace[2pt]
\multicolumn{3}{@{}l@{}}{$\{0,3t-3,11t+3,39t+14,47t+17\}$}\\*
$\{0,18t+10,41t+16,41t+17\}$ & $\{0,23t+11,36t+19,53t+24\}$ & $\{0,7t+2,32t+14,35t+12\}$\\*
$\{0,17t+4,35t+13,47t+18\}$ & $\{0,8t+5,36t+18,41t+18\}$ & $\{0,13t+7,52t+22,52t+24\}$\\*
$\{0,23t+10,48t+23,51t+22\}$ & $\{0,20t+11,33t+15,50t+23\}$ & $\{0,33t+14,44t+19,52t+23\}$\\*
$\{0,11t+6,47t+21,54t+25\}$ & $\{0,15t+5,32t+12,35t+15\}$ & $\{0,30t+15,43t+20,53t+23\}$\\*
$\{0,5t+3,45t+20,50t+22\}$ & $\{0,7t+3,47t+19,50t+21\}$ & $\{0,6t+3,48t+21,54t+23\}$\\*
$\{0,15t+6,39t+16,50t+20\}$ & $\{0,19t+10,48t+22,51t+23\}$ & $\{0,24t+11,27t+11,47t+20\}$\\*
$\{0,24t+12,29t+13,42t+19\}$ & $\{0,17t+6,27t+10,42t+17\}$ & \\
\addlinespace[5pt]
\multicolumn{3}{@{}l@{}}{\textbf{Case $x=5$}; leave $\{18t+10,36t+20,54t+30\}$}\\*\addlinespace[2pt]
\multicolumn{3}{@{}l@{}}{$\{0,3t+2,6t+1,39t+21,54t+31\}$}\\*
$\{0,11t+7,36t+24,41t+23\}$ & $\{0,24t+15,44t+26,47t+23\}$ & $\{0,25t+18,30t+18,48t+27\}$\\*
$\{0,29t+15,36t+21,39t+19\}$ & $\{0,17t+7,40t+20,53t+30\}$ & $\{0,12t+8,30t+19,36t+22\}$\\*
$\{0,11t+5,43t+25,43t+26\}$ & $\{0,25t+15,42t+23,48t+25\}$ & $\{0,23t+11,43t+24,50t+28\}$\\*
$\{0,12t+7,41t+24,52t+30\}$ & $\{0,15t+8,40t+22,48t+29\}$ & $\{0,29t+16,48t+26,48t+28\}$\\*
$\{0,6t+4,50t+29,53t+29\}$ & $\{0,17t+10,25t+16,30t+17\}$ & $\{0,7t+5,47t+26,54t+29\}$\\*
$\{0,23t+12,35t+18,50t+27\}$ & $\{0,20t+12,35t+19,52t+28\}$ & $\{0,10t+5,42t+24,45t+25\}$\\*
$\{0,28t+16,39t+20,52t+29\}$ & $\{0,13t+8,40t+24,45t+26\}$ & $\{0,19t+11,43t+23,51t+28\}$\\
\addlinespace[5pt]
\multicolumn{3}{@{}l@{}}{\textbf{Case $x=6$}; leave $\{18t+12,36t+24,54t+36\}$}\\*\addlinespace[2pt]
\multicolumn{3}{@{}l@{}}{$\{0,5t,20t+13,23t+10,48t+31\}$}\\*
$\{0,24t+18,47t+29,47t+30\}$ & $\{0,24t+13,36t+23,39t+22\}$ & $\{0,8t+5,44t+30,47t+28\}$\\*
$\{0,17t+10,29t+19,42t+30\}$ & $\{0,23t+13,35t+21,50t+32\}$ & $\{0,7t+6,36t+27,42t+28\}$\\*
$\{0,28t+19,39t+24,52t+36\}$ & $\{0,15t+12,48t+35,54t+37\}$ & $\{0,10t+6,40t+29,45t+30\}$\\*
$\{0,25t+17,32t+20,52t+35\}$ & $\{0,18t+11,43t+30,48t+32\}$ & $\{0,18t+13,42t+27,50t+35\}$\\*
$\{0,23t+14,29t+18,40t+25\}$ & $\{0,19t+13,43t+29,51t+36\}$ & $\{0,15t+10,40t+28,50t+33\}$\\*
$\{0,33t+22,40t+26,53t+36\}$ & $\{0,3t+1,51t+35,54t+35\}$ & $\{0,6t+3,47t+31,50t+34\}$\\*
$\{0,12t+7,45t+31,48t+33\}$ & $\{0,8t+6,40t+27,47t+32\}$ & $\{0,29t+20,42t+29,53t+35\}$\\*
$\{0,11t+8,30t+20,30t+22\}$ &  & \\
\addlinespace[5pt]
\multicolumn{3}{@{}l@{}}{\textbf{Case $x=7$}; leave $\{18t+14,36t+28,54t+42\}$}\\*\addlinespace[2pt]
\multicolumn{3}{@{}l@{}}{$\{0,11t+7,36t+30,39t+28,54t+43\}$}\\*
$\{0,17t+12,23t+14,23t+16\}$ & $\{0,36t+31,36t+32,41t+32\}$ & $\{0,8t+8,47t+35,47t+38\}$\\*
$\{0,15t+14,44t+37,47t+37\}$ & $\{0,7t+7,51t+42,54t+41\}$ & $\{0,20t+19,30t+25,43t+34\}$\\*
$\{0,15t+12,39t+29,50t+37\}$ & $\{0,19t+16,48t+38,51t+41\}$ & $\{0,19t+14,44t+36,51t+40\}$\\*
$\{0,28t+23,40t+31,48t+40\}$ & $\{0,15t+13,27t+20,40t+33\}$ & $\{0,23t+18,42t+33,47t+36\}$\\*
$\{0,15t+10,42t+31,50t+38\}$ & $\{0,20t+18,45t+36,52t+42\}$ & $\{0,17t+14,42t+35,50t+41\}$\\*
$\{0,6t+3,36t+29,39t+31\}$ & $\{0,27t+22,45t+37,50t+39\}$ & $\{0,28t+22,40t+32,52t+41\}$\\*
$\{0,25t+19,35t+27,42t+32\}$ & $\{0,20t+16,50t+40,53t+41\}$ & $\{0,13t+10,42t+34,48t+39\}$\\*
$\{0,13t+12,43t+35,53t+42\}$ & $\{0,15t+11,35t+26,48t+37\}$ & \\
\addlinespace[5pt]
\multicolumn{3}{@{}l@{}}{\textbf{Case $x=8$}; leave $\{18t+16,36t+32,54t+48\}$}\\*\addlinespace[2pt]
\multicolumn{3}{@{}l@{}}{$\{0,3,36t+36,39t+34,47t+43\}$}\\*
$\{0,24t+20,42t+35,47t+37\}$ & $\{0,18t+18,41t+34,54t+49\}$ & $\{0,35t+29,41t+35,47t+38\}$\\*
$\{0,36t+35,43t+40,53t+48\}$ & $\{0,13t+13,25t+24,30t+25\}$ & $\{0,24t+21,44t+40,47t+39\}$\\*
$\{0,32t+28,35t+32,52t+48\}$ & $\{0,28t+24,48t+45,51t+45\}$ & $\{0,15t+15,48t+43,54t+47\}$\\*
$\{0,3t+2,32t+27,35t+28\}$ & $\{0,23t+20,36t+34,51t+46\}$ & $\{0,11t+9,40t+35,50t+42\}$\\*
$\{0,13t+10,32t+29,43t+39\}$ & $\{0,11t+8,41t+36,44t+39\}$ & $\{0,6t+5,48t+44,53t+47\}$\\*
$\{0,15t+13,30t+27,40t+33\}$ & $\{0,25t+21,43t+38,50t+46\}$ & $\{0,19t+18,42t+37,47t+41\}$\\*
$\{0,8t+7,50t+43,50t+45\}$ & $\{0,33t+30,45t+40,52t+47\}$ & $\{0,20t+18,33t+29,50t+44\}$\\*
$\{0,13t+12,40t+34,48t+42\}$ & $\{0,17t+14,45t+39,52t+45\}$ & $\{0,27t+23,27t+24,52t+46\}$\\
\addlinespace[5pt]
\end{longtable}}
{\small\setstretch{1.0}\setlength{\tabcolsep}{5pt}\renewcommand{\arraystretch}{1.0}
\begin{longtable}{@{}lll@{}}
\caption{Completion base blocks for $v=108t+12x+7$.}\label{tab:completion-pdp7}\\
\toprule \multicolumn{3}{c}{Normalized base blocks; $t\geq2$}\\\midrule
\endfirsthead
\caption[]{Completion base blocks for $v=108t+12x+7$. (continued)}\\
\toprule \multicolumn{3}{c}{Normalized base blocks; $t\geq2$}\\\midrule
\endhead
\midrule\multicolumn{3}{r}{\emph{Continued on the next page}}\\
\endfoot
\bottomrule\endlastfoot
\multicolumn{3}{@{}l@{}}{\textbf{Case $x=-1$}; leave $\{18t-1,36t-2,54t-3\}$}\\*\addlinespace[2pt]
$\{0,24t,44t-1,47t-4\}$ & $\{0,36t+1,48t,53t-2\}$ & $\{0,29t-2,32t-4,52t-3\}$\\*
$\{0,12t,51t-4,51t-2\}$ & $\{0,23t-3,33t-3,50t-3\}$ & $\{0,15t-2,48t-4,51t-3\}$\\*
$\{0,13t+1,45t-1,52t-2\}$ & $\{0,33t-1,41t,48t-2\}$ & $\{0,23t,29t-1,48t-1\}$\\*
$\{0,5t-1,41t-1,44t-2\}$ & $\{0,25t,35t-1,42t-1\}$ & $\{0,20t,33t,43t-2\}$\\*
$\{0,19t-2,32t-3,47t-3\}$ & $\{0,8t-1,48t-3,53t-3\}$ & $\{0,8t,35t-3,35t-2\}$\\*
$\{0,11t,30t-1,41t-2\}$ & $\{0,17t-2,41t-3,44t-3\}$ & \\
\addlinespace[5pt]
\multicolumn{3}{@{}l@{}}{\textbf{Case $x=0$}; leave $\{18t+1,36t+2,54t+3\}$}\\*\addlinespace[2pt]
$\{0,2,23t,23t+1\}$ & $\{0,3t,47t+3,50t\}$ & $\{0,3t+2,39t+3,42t+1\}$\\*
$\{0,18t+2,35t,48t+2\}$ & $\{0,28t,39t,47t+2\}$ & $\{0,29t+1,32t+2,52t+4\}$\\*
$\{0,17t-1,42t+2,53t+3\}$ & $\{0,27t+1,32t,52t+3\}$ & $\{0,15t-1,39t+2,50t+1\}$\\*
$\{0,13t+1,41t+2,54t+2\}$ & $\{0,33t+3,43t+2,51t+3\}$ & $\{0,12t,42t+3,48t+3\}$\\*
$\{0,12t+1,39t+1,45t+2\}$ & $\{0,44t+2,47t+1,52t+2\}$ & $\{0,17t+1,45t+3,50t+3\}$\\*
$\{0,20t+1,35t+1,50t+2\}$ & $\{0,23t+2,30t+2,40t+2\}$ & $\{0,19t+1,43t+3,51t+2\}$\\
\addlinespace[5pt]
\multicolumn{3}{@{}l@{}}{\textbf{Case $x=1$}; leave $\{18t+3,36t+6,54t+9\}$}\\*\addlinespace[2pt]
$\{0,2,23t+2,23t+3\}$ & $\{0,7t,32t+4,35t+2\}$ & $\{0,3t+1,47t+8,50t+5\}$\\*
$\{0,11t,41t+7,47t+7\}$ & $\{0,8t+2,47t+5,50t+8\}$ & $\{0,17t+1,45t+6,53t+9\}$\\*
$\{0,20t+4,39t+7,47t+6\}$ & $\{0,13t+4,42t+8,48t+7\}$ & $\{0,28t+4,40t+7,51t+9\}$\\*
$\{0,27t+3,40t+6,52t+8\}$ & $\{0,20t+5,30t+6,48t+8\}$ & $\{0,18t+4,43t+7,51t+7\}$\\*
$\{0,15t+4,51t+8,54t+8\}$ & $\{0,29t+5,39t+5,42t+7\}$ & $\{0,30t+5,33t+4,50t+7\}$\\*
$\{0,30t+4,45t+7,53t+8\}$ & $\{0,15t+2,35t+5,50t+6\}$ & $\{0,17t+2,41t+6,53t+7\}$\\*
$\{0,33t+5,39t+6,44t+6\}$ &  & \\
\addlinespace[5pt]
\multicolumn{3}{@{}l@{}}{\textbf{Case $x=2$}; leave $\{18t+5,36t+10,54t+15\}$}\\*\addlinespace[2pt]
$\{0,36t+13,39t+10,39t+11\}$ & $\{0,12t+3,39t+9,47t+9\}$ & $\{0,13t+5,41t+10,54t+14\}$\\*
$\{0,30t+11,47t+13,53t+14\}$ & $\{0,18t+7,29t+7,41t+11\}$ & $\{0,23t+7,29t+9,52t+15\}$\\*
$\{0,11t+2,47t+14,52t+14\}$ & $\{0,36t+9,39t+8,47t+10\}$ & $\{0,11t+3,36t+11,44t+12\}$\\*
$\{0,23t+5,43t+10,51t+13\}$ & $\{0,13t+3,43t+11,43t+13\}$ & $\{0,25t+6,35t+7,50t+11\}$\\*
$\{0,28t+6,48t+13,51t+14\}$ & $\{0,33t+7,50t+12,53t+15\}$ & $\{0,18t+6,33t+8,50t+14\}$\\*
$\{0,25t+7,42t+11,45t+11\}$ & $\{0,15t+5,43t+12,50t+13\}$ & $\{0,20t+6,35t+9,47t+11\}$\\*
$\{0,17t+3,47t+12,52t+13\}$ & $\{0,40t+10,45t+12,48t+14\}$ & \\
\addlinespace[5pt]
\multicolumn{3}{@{}l@{}}{\textbf{Case $x=3$}; leave $\{18t+7,36t+14,54t+21\}$}\\*\addlinespace[2pt]
$\{0,2,35t+12,35t+13\}$ & $\{0,24t+10,44t+18,47t+15\}$ & $\{0,23t+6,36t+13,41t+15\}$\\*
$\{0,8t+5,47t+17,50t+21\}$ & $\{0,17t+4,47t+19,53t+21\}$ & $\{0,13t+8,30t+13,41t+17\}$\\*
$\{0,25t+12,28t+10,48t+19\}$ & $\{0,11t+6,43t+18,50t+19\}$ & $\{0,23t+8,47t+16,50t+18\}$\\*
$\{0,8t+3,33t+12,41t+14\}$ & $\{0,13t+6,42t+18,53t+20\}$ & $\{0,11t+5,47t+20,50t+20\}$\\*
$\{0,29t+11,41t+16,44t+17\}$ & $\{0,29t+13,48t+21,53t+22\}$ & $\{0,28t+11,39t+14,51t+20\}$\\*
$\{0,7t+3,47t+18,52t+21\}$ & $\{0,30t+14,33t+13,48t+20\}$ & $\{0,20t+7,27t+9,45t+17\}$\\*
$\{0,17t+7,20t+10,30t+12\}$ & $\{0,15t+5,43t+17,51t+21\}$ & $\{0,17t+6,42t+17,52t+20\}$\\
\addlinespace[5pt]
\multicolumn{3}{@{}l@{}}{\textbf{Case $x=4$}; leave $\{18t+9,36t+18,54t+27\}$}\\*\addlinespace[2pt]
$\{0,2,23t+9,23t+10\}$ & $\{0,6t+2,36t+21,39t+18\}$ & $\{0,39t+16,42t+19,47t+21\}$\\*
$\{0,12t+8,44t+24,47t+22\}$ & $\{0,11t+8,44t+23,51t+28\}$ & $\{0,13t+10,45t+24,52t+27\}$\\*
$\{0,24t+11,35t+15,53t+26\}$ & $\{0,15t+8,42t+20,50t+26\}$ & $\{0,11t+6,50t+25,53t+27\}$\\*
$\{0,30t+16,33t+17,50t+27\}$ & $\{0,30t+17,40t+21,47t+23\}$ & $\{0,27t+13,42t+22,47t+25\}$\\*
$\{0,5t+1,47t+24,50t+24\}$ & $\{0,15t+7,39t+20,51t+27\}$ & $\{0,23t+11,40t+19,51t+26\}$\\*
$\{0,25t+13,28t+12,35t+16\}$ & $\{0,25t+14,36t+19,53t+28\}$ & $\{0,13t+7,41t+20,48t+26\}$\\*
$\{0,18t+10,35t+17,48t+25\}$ & $\{0,19t+11,30t+14,43t+23\}$ & $\{0,19t+10,43t+24,48t+24\}$\\*
$\{0,23t+12,42t+24,48t+27\}$ &  & \\
\addlinespace[5pt]
\multicolumn{3}{@{}l@{}}{\textbf{Case $x=5$}; leave $\{15t+10,30t+20,45t+30\}$}\\*\addlinespace[2pt]
$\{0,24t+17,36t+27,51t+34\}$ & $\{0,30t+23,53t+33,53t+34\}$ & $\{0,17t+7,20t+11,35t+19\}$\\*
$\{0,28t+17,36t+25,39t+22\}$ & $\{0,36t+23,44t+29,47t+27\}$ & $\{0,13t+9,48t+29,54t+33\}$\\*
$\{0,17t+8,47t+30,50t+30\}$ & $\{0,8t+4,44t+30,47t+29\}$ & $\{0,19t+12,48t+31,48t+33\}$\\*
$\{0,20t+12,45t+29,50t+33\}$ & $\{0,23t+12,43t+27,48t+30\}$ & $\{0,8t+5,43t+26,50t+31\}$\\*
$\{0,7t+3,42t+27,47t+28\}$ & $\{0,12t+9,39t+24,51t+32\}$ & $\{0,23t+16,33t+21,50t+32\}$\\*
$\{0,17t+10,28t+16,41t+26\}$ & $\{0,24t+15,29t+20,52t+33\}$ & $\{0,28t+19,48t+32,51t+33\}$\\*
$\{0,11t+7,44t+27,52t+34\}$ & $\{0,11t+8,36t+24,43t+28\}$ & $\{0,12t+7,41t+25,44t+28\}$\\*
$\{0,17t+9,35t+22,40t+24\}$ & $\{0,17t+12,20t+14,35t+23\}$ & \\
\addlinespace[5pt]
\multicolumn{3}{@{}l@{}}{\textbf{Case $x=6$}; leave $\{18t+13,36t+26,54t+39\}$}\\*\addlinespace[2pt]
$\{0,24t+19,47t+31,47t+34\}$ & $\{0,3t-1,39t+24,39t+26\}$ & $\{0,25t+21,28t+19,48t+35\}$\\*
$\{0,12t+10,29t+21,35t+23\}$ & $\{0,24t+16,39t+25,54t+38\}$ & $\{0,15t+11,44t+34,50t+35\}$\\*
$\{0,13t+9,43t+34,48t+34\}$ & $\{0,5t+1,47t+33,50t+34\}$ & $\{0,27t+18,42t+30,47t+32\}$\\*
$\{0,24t+15,32t+22,39t+29\}$ & $\{0,8t+9,50t+37,50t+38\}$ & $\{0,20t+13,33t+25,40t+30\}$\\*
$\{0,15t+10,45t+34,51t+39\}$ & $\{0,18t+14,30t+23,43t+33\}$ & $\{0,8t+8,40t+31,48t+37\}$\\*
$\{0,19t+14,48t+36,51t+38\}$ & $\{0,19t+13,39t+28,52t+39\}$ & $\{0,11t+7,47t+35,53t+38\}$\\*
$\{0,25t+20,28t+20,35t+26\}$ & $\{0,27t+19,44t+33,51t+37\}$ & $\{0,10t+8,43t+32,53t+39\}$\\*
$\{0,17t+12,29t+20,40t+28\}$ & $\{0,33t+23,39t+27,50t+36\}$ & $\{0,25t+18,28t+21,52t+38\}$\\
\addlinespace[5pt]
\multicolumn{3}{@{}l@{}}{\textbf{Case $x=7$}; leave $\{18t+15,36t+30,54t+45\}$}\\*\addlinespace[2pt]
$\{0,25t+25,25t+26,48t+40\}$ & $\{0,36t+32,39t+30,39t+33\}$ & $\{0,8t+10,47t+39,47t+41\}$\\*
$\{0,11t+10,36t+34,41t+35\}$ & $\{0,18t+17,43t+40,48t+43\}$ & $\{0,29t+23,42t+37,47t+37\}$\\*
$\{0,24t+22,44t+39,47t+38\}$ & $\{0,15t+15,44t+40,47t+40\}$ & $\{0,15t+12,43t+36,51t+45\}$\\*
$\{0,15t+13,39t+32,50t+40\}$ & $\{0,15t+11,45t+39,51t+42\}$ & $\{0,24t+18,32t+26,51t+43\}$\\*
$\{0,33t+30,43t+39,50t+43\}$ & $\{0,19t+16,42t+35,54t+44\}$ & $\{0,23t+17,30t+24,40t+32\}$\\*
$\{0,17t+12,42t+34,50t+41\}$ & $\{0,13t+11,43t+38,48t+42\}$ & $\{0,20t+16,35t+30,52t+44\}$\\*
$\{0,20t+19,25t+21,32t+29\}$ & $\{0,32t+27,45t+40,52t+45\}$ & $\{0,27t+24,33t+28,40t+34\}$\\*
$\{0,10t+7,50t+42,53t+44\}$ & $\{0,24t+21,48t+41,51t+44\}$ & $\{0,13t+12,42t+36,53t+45\}$\\*
$\{0,23t+18,35t+29,41t+34\}$ &  & \\
\addlinespace[5pt]
\end{longtable}}
{\small\setstretch{1.0}\setlength{\tabcolsep}{5pt}\renewcommand{\arraystretch}{1.0}
\begin{longtable}{@{}lll@{}}
\caption{Completion base blocks for $v=108t+12x+11$.}\label{tab:completion-pdp11}\\
\toprule \multicolumn{3}{c}{Normalized base blocks; $t\geq2$}\\\midrule
\endfirsthead
\caption[]{Completion base blocks for $v=108t+12x+11$. (continued)}\\
\toprule \multicolumn{3}{c}{Normalized base blocks; $t\geq2$}\\\midrule
\endhead
\midrule\multicolumn{3}{r}{\emph{Continued on the next page}}\\
\endfoot
\bottomrule\endlastfoot
\multicolumn{3}{@{}l@{}}{\textbf{Case $x=2$}; leave $\{18t+5,36t+10,54t+15\}$}\\*\addlinespace[2pt]
\multicolumn{3}{@{}l@{}}{$\{0,3t+3,30t+11,36t+13,53t+15\}\ \ \{0,13t+6,18t+6,48t+14,54t+17\}$}\\*
$\{0,24t+8,44t+14,47t+11\}$ & $\{0,8t+4,47t+12,47t+13\}$ & $\{0,11t+1,41t+10,44t+12\}$\\*
$\{0,23t+5,23t+7,40t+10\}$ & $\{0,7t+2,32t+11,35t+9\}$ & $\{0,27t+6,32t+9,47t+14\}$\\*
$\{0,19t+5,32t+10,42t+11\}$ & $\{0,11t+2,40t+11,50t+13\}$ & $\{0,15t+3,43t+12,51t+15\}$\\*
$\{0,19t+6,43t+13,54t+16\}$ & $\{0,25t+8,42t+12,53t+16\}$ & $\{0,3t+1,48t+15,51t+14\}$\\*
$\{0,27t+7,39t+10,52t+14\}$ & $\{0,24t+6,29t+8,41t+12\}$ & $\{0,32t+8,44t+13,52t+15\}$\\*
$\{0,30t+10,35t+11,50t+15\}$ & $\{0,8t+1,50t+14,53t+14\}$ & \\
\addlinespace[5pt]
\multicolumn{3}{@{}l@{}}{\textbf{Case $x=3$}; leave $\{18t+7,36t+14,54t+21\}$}\\*\addlinespace[2pt]
\multicolumn{3}{@{}l@{}}{$\{0,2,20t+10,23t+7,53t+22\}\ \ \{0,3t+3,42t+15,50t+19,53t+21\}$}\\*
$\{0,17t+4,23t+6,28t+9\}$ & $\{0,24t+8,35t+11,47t+17\}$ & $\{0,13t+7,42t+18,52t+20\}$\\*
$\{0,36t+16,39t+14,51t+21\}$ & $\{0,11t+2,41t+16,47t+19\}$ & $\{0,24t+10,41t+15,54t+23\}$\\*
$\{0,29t+12,44t+19,47t+20\}$ & $\{0,19t+7,43t+18,54t+22\}$ & $\{0,5t+2,35t+14,40t+14\}$\\*
$\{0,7t+4,43t+19,50t+21\}$ & $\{0,17t+6,42t+17,50t+20\}$ & $\{0,20t+9,44t+18,47t+18\}$\\*
$\{0,10t+3,35t+13,42t+16\}$ & $\{0,13t+6,40t+16,52t+21\}$ & $\{0,19t+8,48t+21,51t+20\}$\\*
$\{0,28t+12,33t+13,48t+19\}$ & $\{0,23t+8,40t+15,48t+20\}$ & $\{0,17t+8,45t+18,45t+19\}$\\
\addlinespace[5pt]
\multicolumn{3}{@{}l@{}}{\textbf{Case $x=4$}; leave $\{18t+9,36t+18,54t+27\}$}\\*\addlinespace[2pt]
\multicolumn{3}{@{}l@{}}{$\{0,2,36t+22,39t+19,47t+25\}\ \ \{0,7t+3,17t+6,47t+21,50t+25\}$}\\*
$\{0,12t+8,32t+18,35t+16\}$ & $\{0,25t+14,25t+15,48t+24\}$ & $\{0,13t+9,41t+24,48t+28\}$\\*
$\{0,10t+4,27t+14,30t+17\}$ & $\{0,13t+10,41t+23,52t+28\}$ & $\{0,24t+11,41t+20,47t+22\}$\\*
$\{0,24t+14,27t+13,51t+26\}$ & $\{0,24t+10,35t+17,54t+28\}$ & $\{0,36t+21,48t+27,53t+28\}$\\*
$\{0,12t+7,41t+22,52t+26\}$ & $\{0,28t+14,43t+23,48t+26\}$ & $\{0,6t+3,50t+27,53t+27\}$\\*
$\{0,13t+7,42t+23,45t+24\}$ & $\{0,33t+18,41t+21,52t+27\}$ & $\{0,15t+8,44t+22,50t+26\}$\\*
$\{0,15t+7,32t+15,45t+23\}$ & $\{0,18t+10,51t+27,54t+29\}$ & $\{0,20t+11,25t+13,44t+23\}$\\*
$\{0,8t+5,40t+21,48t+25\}$ &  & \\
\addlinespace[5pt]
\multicolumn{3}{@{}l@{}}{\textbf{Case $x=5$}; leave $\{18t+11,36t+22,54t+33\}$}\\*\addlinespace[2pt]
\multicolumn{3}{@{}l@{}}{$\{0,12t+9,15t+7,39t+24,51t+34\}\ \ \{0,11t+7,17t+8,50t+30,53t+34\}$}\\*
$\{0,23t+10,23t+11,23t+13\}$ & $\{0,8t+5,44t+28,47t+27\}$ & $\{0,10t+5,40t+27,43t+28\}$\\*
$\{0,13t+9,45t+29,48t+29\}$ & $\{0,24t+16,30t+19,47t+28\}$ & $\{0,20t+13,40t+25,48t+33\}$\\*
$\{0,6t+4,50t+31,53t+33\}$ & $\{0,27t+16,42t+26,54t+34\}$ & $\{0,19t+11,44t+29,51t+32\}$\\*
$\{0,29t+19,35t+21,48t+31\}$ & $\{0,24t+15,47t+30,54t+35\}$ & $\{0,27t+17,42t+28,52t+34\}$\\*
$\{0,10t+7,43t+27,50t+33\}$ & $\{0,17t+12,28t+18,36t+25\}$ & $\{0,23t+16,28t+17,48t+32\}$\\*
$\{0,15t+9,45t+30,50t+32\}$ & $\{0,23t+14,40t+24,51t+33\}$ & $\{0,8t+6,41t+27,44t+30\}$\\*
$\{0,20t+14,35t+22,52t+33\}$ & $\{0,30t+18,41t+26,48t+30\}$ & \\
\addlinespace[5pt]
\multicolumn{3}{@{}l@{}}{\textbf{Case $x=6$}; leave $\{18t+13,36t+26,54t+39\}$}\\*\addlinespace[2pt]
\multicolumn{3}{@{}l@{}}{$\{0,3,6t+4,23t+15,48t+37\}\ \ \ \{0,3t-2,18t+12,23t+13,47t+33\}$}\\*
$\{0,39t+25,47t+32,47t+34\}$ & $\{0,32t+22,39t+26,52t+39\}$ & $\{0,25t+21,28t+21,48t+35\}$\\*
$\{0,3t-1,39t+28,39t+29\}$ & $\{0,27t+21,30t+25,54t+40\}$ & $\{0,11t+8,44t+33,50t+35\}$\\*
$\{0,24t+16,44t+32,51t+38\}$ & $\{0,12t+9,44t+34,52t+40\}$ & $\{0,36t+27,43t+32,51t+40\}$\\*
$\{0,11t+9,41t+31,51t+37\}$ & $\{0,13t+12,32t+26,43t+33\}$ & $\{0,10t+8,40t+32,45t+34\}$\\*
$\{0,15t+12,47t+35,50t+36\}$ & $\{0,33t+27,45t+35,48t+38\}$ & $\{0,13t+11,42t+31,48t+36\}$\\*
$\{0,18t+15,24t+18,42t+32\}$ & $\{0,17t+12,50t+38,53t+40\}$ & $\{0,29t+22,41t+32,54t+41\}$\\*
$\{0,15t+10,40t+30,50t+37\}$ & $\{0,23t+16,40t+29,53t+39\}$ & $\{0,24t+19,32t+24,51t+39\}$\\
\addlinespace[5pt]
\multicolumn{3}{@{}l@{}}{\textbf{Case $x=7$}; leave $\{18t+15,36t+30,54t+45\}$}\\*\addlinespace[2pt]
\multicolumn{3}{@{}l@{}}{$\{0,3,28t+25,36t+35,39t+33\}\ \ \{0,3t-1,15t+10,44t+36,51t+44\}$}\\*
$\{0,20t+19,20t+21,40t+36\}$ & $\{0,30t+27,30t+28,53t+44\}$ & $\{0,15t+12,32t+26,47t+37\}$\\*
$\{0,25t+20,35t+27,50t+43\}$ & $\{0,27t+20,30t+25,47t+38\}$ & $\{0,12t+10,45t+40,51t+42\}$\\*
$\{0,23t+19,47t+40,50t+40\}$ & $\{0,24t+20,44t+40,47t+41\}$ & $\{0,6t+4,42t+37,47t+39\}$\\*
$\{0,19t+15,39t+31,54t+46\}$ & $\{0,15t+14,44t+39,50t+42\}$ & $\{0,43t+36,51t+45,54t+47\}$\\*
$\{0,7t+7,36t+31,39t+35\}$ & $\{0,13t+13,40t+35,48t+43\}$ & $\{0,17t+16,30t+26,40t+34\}$\\*
$\{0,33t+27,48t+40,51t+43\}$ & $\{0,13t+12,41t+36,48t+41\}$ & $\{0,25t+22,48t+42,53t+45\}$\\*
$\{0,11t+10,43t+37,53t+46\}$ & $\{0,39t+34,45t+39,52t+45\}$ & $\{0,27t+23,33t+29,44t+38\}$\\*
$\{0,19t+16,44t+37,52t+44\}$ &  & \\
\addlinespace[5pt]
\multicolumn{3}{@{}l@{}}{\textbf{Case $x=8$}; leave $\{18t+17,36t+34,54t+51\}$}\\*\addlinespace[2pt]
\multicolumn{3}{@{}l@{}}{$\{0,3t+6,42t+39,42t+43,53t+52\}\ \ \{0,6t+3,36t+36,39t+35,54t+52\}$}\\*
$\{0,25t+25,25t+27,48t+44\}$ & $\{0,29t+27,39t+34,52t+50\}$ & $\{0,24t+24,27t+24,47t+42\}$\\*
$\{0,10t+8,30t+30,35t+31\}$ & $\{0,30t+32,33t+34,50t+51\}$ & $\{0,15t+13,44t+43,51t+51\}$\\*
$\{0,13t+13,48t+45,48t+48\}$ & $\{0,23t+20,41t+39,47t+43\}$ & $\{0,17t+14,50t+47,53t+51\}$\\*
$\{0,13t+15,45t+45,52t+51\}$ & $\{0,19t+18,44t+44,47t+45\}$ & $\{0,23t+22,40t+37,47t+44\}$\\*
$\{0,15t+15,43t+43,50t+48\}$ & $\{0,11t+12,44t+42,52t+52\}$ & $\{0,10t+10,30t+31,35t+34\}$\\*
$\{0,42t+42,50t+49,50t+50\}$ & $\{0,28t+26,43t+42,48t+46\}$ & $\{0,17t+16,23t+21,36t+35\}$\\*
$\{0,30t+29,40t+38,48t+47\}$ & $\{0,13t+12,42t+40,45t+43\}$ & $\{0,27t+27,42t+41,54t+53\}$\\*
$\{0,12t+13,39t+38,45t+44\}$ & $\{0,11t+11,40t+40,51t+50\}$ & \\
\addlinespace[5pt]
\multicolumn{3}{@{}l@{}}{\textbf{Case $x=9$}; leave $\{18t+19,36t+38,54t+57\}$}\\*\addlinespace[2pt]
\multicolumn{3}{@{}l@{}}{$\{0,4,36t+43,39t+42,47t+54\}\ \ \{0,3t+2,35t+35,48t+53,54t+58\}$}\\*
$\{0,17t+16,23t+20,23t+23\}$ & $\{0,23t+21,43t+46,53t+57\}$ & $\{0,24t+24,39t+39,39t+41\}$\\*
$\{0,25t+26,42t+46,50t+57\}$ & $\{0,23t+22,30t+31,50t+53\}$ & $\{0,8t+9,44t+49,47t+49\}$\\*
$\{0,7t+7,42t+45,47t+48\}$ & $\{0,24t+27,36t+42,41t+44\}$ & $\{0,13t+15,42t+44,45t+49\}$\\*
$\{0,15t+16,47t+51,50t+52\}$ & $\{0,29t+31,41t+45,53t+56\}$ & $\{0,19t+21,43t+47,51t+57\}$\\*
$\{0,19t+20,44t+50,54t+59\}$ & $\{0,12t+12,29t+30,40t+42\}$ & $\{0,29t+32,47t+53,52t+57\}$\\*
$\{0,17t+19,36t+41,42t+47\}$ & $\{0,27t+29,40t+43,52t+56\}$ & $\{0,25t+29,33t+37,43t+49\}$\\*
$\{0,30t+33,43t+50,50t+56\}$ & $\{0,15t+18,45t+50,50t+55\}$ & $\{0,15t+19,48t+54,48t+55\}$\\*
$\{0,10t+10,40t+45,43t+48\}$ & $\{0,27t+28,40t+44,47t+52\}$ & $\{0,23t+24,50t+54,53t+58\}$\\
\addlinespace[5pt]
\multicolumn{3}{@{}l@{}}{\textbf{Case $x=10$}; leave $\{18t+21,36t+42,54t+63\}$}\\*\addlinespace[2pt]
\multicolumn{3}{@{}l@{}}{$\{0,6t+5,23t+22,35t+38,53t+62\}\ \ \{0,8t+13,11t+12,41t+51,47t+58\}$}\\*
$\{0,36t+44,36t+45,36t+48\}$ & $\{0,12t+14,45t+55,48t+61\}$ & $\{0,39t+43,47t+53,47t+55\}$\\*
$\{0,17t+21,40t+44,53t+64\}$ & $\{0,24t+27,27t+31,39t+44\}$ & $\{0,24t+30,41t+48,47t+54\}$\\*
$\{0,20t+26,44t+52,52t+63\}$ & $\{0,30t+37,35t+40,48t+59\}$ & $\{0,25t+32,28t+32,43t+52\}$\\*
$\{0,7t+8,48t+58,51t+63\}$ & $\{0,19t+24,48t+60,51t+62\}$ & $\{0,23t+25,40t+45,50t+58\}$\\*
$\{0,13t+18,40t+48,48t+57\}$ & $\{0,11t+14,44t+54,51t+61\}$ & $\{0,20t+24,50t+62,53t+63\}$\\*
$\{0,18t+23,28t+34,43t+53\}$ & $\{0,20t+27,25t+33,45t+56\}$ & $\{0,7t+10,42t+52,47t+56\}$\\*
$\{0,28t+33,41t+49,52t+62\}$ & $\{0,20t+25,43t+51,50t+60\}$ & $\{0,30t+36,35t+41,54t+64\}$\\*
$\{0,27t+32,40t+49,50t+59\}$ & $\{0,15t+18,44t+53,50t+61\}$ & $\{0,32t+39,42t+51,45t+54\}$\\*
$\{0,25t+31,42t+50,54t+65\}$ &  & \\
\addlinespace[5pt]
\end{longtable}}
\end{appendices}

\end{document}